\documentclass[11pt,a4paper]{article}
\usepackage[margin=2.5cm]{geometry}
\usepackage{amsmath,amssymb,amsthm,mathtools}
\usepackage{enumitem}
\usepackage{booktabs}
\usepackage{longtable}
\usepackage{array}
\usepackage{graphicx}
\usepackage{xcolor}
\usepackage[colorlinks=true,linkcolor=blue!50!black,citecolor=blue!50!black,urlcolor=blue!50!black]{hyperref}

\newtheorem{theorem}{Theorem}[section]
\newtheorem{lemma}[theorem]{Lemma}
\newtheorem{proposition}[theorem]{Proposition}
\newtheorem{corollary}[theorem]{Corollary}
\newtheorem{mainthm}{Theorem}

\theoremstyle{definition}
\newtheorem{definition}[theorem]{Definition}

\theoremstyle{remark}
\newtheorem{remark}[theorem]{Remark}

\newcommand{\F}{\mathbb{F}}
\newcommand{\Tr}{\operatorname{Tr}}
\newcommand{\tr}{\operatorname{tr}}
\newcommand{\Ker}{\operatorname{Ker}}
\newcommand{\adj}{\operatorname{adj}}
\newcommand{\GL}{\mathrm{GL}}
\newcommand{\cF}{\mathcal{F}}
\newcommand{\cG}{\mathcal{G}}
\newcommand{\cN}{\mathcal{N}}
\newcommand{\IG}{\mathcal{G}^{\mathrm{IK}}}
\newcommand{\IGp}{\mathcal{G}^{\prime\,\mathrm{IK}}}
\newcommand{\IF}{\mathcal{F}^{\mathrm{IK}}}
\newcommand{\IFp}{\mathcal{F}^{\prime\,\mathrm{IK}}}

\title{Removing the condition $3\nmid m$ from bivariate APN families}
\author{Marco Calderini\\[2pt]
{\small Department of Mathematics, University of Trento, Italy}\\
{\small \href{mailto:marco.calderini@unitn.it}{\texttt{marco.calderini@unitn.it}}}}
\date{}

\begin{document}
\maketitle

\begin{abstract}

Several infinite families of quadratic APN functions on $\F_{2^{2m}}$, written in bivariate form, require the condition $3\nmid m$. This restriction comes from the order-three matrix associated with the polynomial $x^{q+1}+xy^q+y^{q+1}$. Following an idea of Calderini, Li and Villa, we replace this polynomial by $x^{q+1}+xy^q+\alpha y^{q+1}$, where $x^{q+1}+x+\alpha$ has no root in $\F_{2^m}$, and determine suitable second components.

We prove that the resulting extension of G{\"o}lo{\u{g}}lu's family $\cF_2$ is APN for every odd $m$, including $3\mid m$, and that it is linearly equivalent to case i) of the relative-trace family of Zheng, Kan, Li, Peng and Tang. We show that every member is $3$-to-$1$ and hence has the classical Walsh spectrum, that the parameter $\alpha$ does not affect the CCZ-class, and that for odd $m\ge5$ the family contains exactly $\varphi(m)/2$ CCZ-inequivalent functions. The last result confirms, for case i), a conjecture of Zheng et al.

We also extend the switching family $F_1$ of Helleseth, Ichanska and Kaleyski to all $m$, odd or even, and the switching-type families $\cG_0,\cG_1$, whose APN property was proved by Shi, Qu and Li, to all odd $m$, in both cases including $3\mid m$. The proofs rely on a matrix approach based on twisted conjugacy. Finally, for $m=9$, ortho-derivative differential spectra show that the extensions of the switching families give three APN functions on $\F_2^{18}$ that are pairwise CCZ-inequivalent and inequivalent to all known infinite families defined in this dimension.
\end{abstract}


\section{Introduction}

Let $n$ be a positive integer and $\F_{2^n}$ be the finite fields with $2^n$ elements.
Any function $F : \F_{2^n} \to \F_{2^n}$ can be expressed as a polynomial of the form
$F(x) =\sum_{i=0}^{2^n-1}a_ix^i\in\F_{2^n}[x]$. This is called the \emph{univariate representation} of $F$, and it is unique. When $n=2m$ we can identify $\F_{2^n}$ with $\F_{2^m} \times \F_{2^m}$, and $F$ can be represented as a (bivariate)
polynomial in $\F_{2^m} [x, y] \times \F_{2^m} [x, y]$, whose two coordinates are reduced modulo $x^{2^m}-x$ and $y^{2^m}-y$; this is the \emph{bivariate representation} of $F$.

For a nonnegative integer $d$, let $\mathrm{wt}_2(d)$ be the number of ones in the binary expansion of $d$. The \emph{algebraic degree} of $F(x)=\sum_{d=0}^{2^n-1}a_dx^d$ is
\[
 \deg(F)=\max\{\mathrm{wt}_2(d):0\le d\le 2^n-1,\ a_d\ne0\}.
\]
It can also be read off the bivariate representation $F=[f,g]$. Viewed as a function on $\F_{2^m}^2\cong\F_2^n$, a monomial $x^{d_1}y^{d_2}$ with $0\le d_1,d_2\le 2^m-1$ has algebraic degree $\mathrm{wt}_2(d_1)+\mathrm{wt}_2(d_2)$, so
\[
 \deg(F)=\max\{\mathrm{wt}_2(d_1)+\mathrm{wt}_2(d_2): x^{d_1}y^{d_2}\ \text{has a nonzero coefficient in } f \text{ or } g\}.
\]
Functions of algebraic degree $2$ are called \emph{quadratic}. In bivariate form, $F=[f,g]$ is quadratic if and only if $\mathrm{wt}_2(d_1)+\mathrm{wt}_2(d_2)\le2$ for every monomial $x^{d_1}y^{d_2}$ of $f$ and $g$, with equality for at least one of them. For instance, every biprojective function (defined below) is quadratic, and adding a term $R(xy)$ with $R$ an $\F_2$-linear map keeps it quadratic, since each monomial $(xy)^{2^j}$ has degree $2$.

A function $F\colon\F_{2^n}\to\F_{2^n}$ is \emph{almost perfect nonlinear} (APN) if, for every $a\ne0$ and every $b$, the equation $F(x+a)+F(x)=b$ has at most two solutions. APN functions offer optimal resistance to differential cryptanalysis~\cite{BS}, as measured by the differential uniformity introduced by Nyberg~\cite{Nyberg}. For even $n$, constructing infinite families of APN functions is a central problem; see~\cite{Carlet} for background. Most known infinite families are quadratic, and a large part of them can be written in bivariate form on $\F_{2^m}^2$, $n=2m$.

G{\"o}lo{\u{g}}lu~\cite{Gologlu} introduced \emph{biprojective} functions $F=[f,g]$, where $f$ and $g$ are $q$- and $r$-biprojective polynomials. In particular, letting $q=2^k$, a $q$-biprojective
polynomial is defined as $(a,b,c,d)_q:=ax^{q+1} + bx^qy + cxy^q + dy^{q+1} \in\F_{2^m}[x,y]$.

In his work, G{\"o}lo{\u{g}}lu gave a criterion for their APN property and two new families, which we denote $\cF_1$ and $\cF_2$. Both require $\gcd(3k,m)=1$, with $q=2^k$:
\[
 \cF_1=[(1,0,1,1)_q,(1,1,0,1)_{q^2}],\qquad
 \cF_2=[(1,0,1,1)_q,(0,1,1,0)_{q^3}]\ \ (m\text{ odd}).
\]
Calderini, Li and Villa~\cite{CLV} extended $\cF_1$ by replacing the left part with $x^{q+1}+xy^q+\alpha y^{q+1}$, where $\alpha$ is \emph{admissible}, i.e.\ $x^{q+1}+x+\alpha$ has no root in $\F_{2^m}$. The extended family is APN for all $m$ with $\gcd(k,m)=1$. K{\"o}lsch~\cite{Kolsch} then showed three things for it. The parameter $\alpha$ is irrelevant up to equivalence, so the extension gives new functions exactly when $3\mid m$. All its members are $3$-to-$1$ and have the classical Walsh spectrum. Finally, he determined the number of inequivalent members, using the G{\"o}lo{\u{g}}lu--K{\"o}lsch theory of equivalences of biprojective functions~\cite{GK}.

In this paper we extend three further families in the same way. For the first one we also carry out K{\"o}lsch's programme (Walsh spectrum and equivalence classes); for the other two we prove the APN property.

The first family that we take into account is $\cF_2$ by G{\"o}lo{\u{g}}lu. In particular,
let $K=\F_{2^m}$, $q=2^k$ with $\gcd(k,m)=1$, and $\alpha\in K$ be admissible. Put
\begin{equation}\label{eq:ABCD}
 A=(1+\alpha)^q,\qquad B=\alpha,\qquad C=1+\alpha^q+\alpha^{q^2},\qquad D=\alpha(1+\alpha)^{q^2}.
\end{equation}

Family $\cF_2$ can be extended as follows:
\begin{mainthm}\label{thmA}
Let $m$ be odd, $q=2^k$ with $\gcd(k,m)=1$, and $\alpha\in K$ admissible for $q$. The function $F_{\alpha}=F_{\alpha,q}\colon K^2\to K^2$,
\[
 F_\alpha(x,y)=\Bigl(x^{q+1}+xy^q+\alpha y^{q+1},\ (1+\alpha)^q x^{q^3+1}+\alpha x^{q^3}y+(1+\alpha^q+\alpha^{q^2})xy^{q^3}+\alpha(1+\alpha)^{q^2}y^{q^3+1}\Bigr),
\]
that is $F_\alpha=[(1,0,1,\alpha)_q,(A,B,C,D)_{q^3}]$, is APN. For $\alpha=1$ it is G{\"o}lo{\u{g}}lu's $\cF_2$.
\end{mainthm}
Following K{\"o}lsch's approach~\cite{Kolsch}, we obtain:
\begin{mainthm}\label{thmB}
Every $F_\alpha$ of Theorem~\ref{thmA} is $3$-to-$1$ on $K^2\setminus\{0\}$ with $F_\alpha^{-1}(0)=\{0\}$. Hence it has the classical Walsh spectrum $\{0,\pm2^m,\pm2^{m+1}\}$ and nonlinearity $2^{2m-1}-2^m$.
\end{mainthm}

\begin{mainthm}\label{thmC}
Let $m$ be odd and $q=2^k$ with $\gcd(k,m)=1$. For fixed $q$, all $F_{\alpha,q}$ ($\alpha$ admissible) are linearly equivalent, and $F_{\alpha,q}$ is linearly equivalent to $F_{\alpha^{\bar q},\bar q}$ with $\bar q=2^{m-k}$. If $m\ge5$, then $F_{\alpha,q}$ and $F_{\alpha',q'}$ are CCZ-equivalent if and only if $q'\in\{q,\bar q\}$. So the family contains exactly $\varphi(m)/2$ CCZ-classes. If $3\nmid m$, every member is equivalent to a member of $\cF_2$.
\end{mainthm}

It turns out that this extension of $\cF_2$ is not a new family. Zheng, Kan, Li, Peng and Tang~\cite{ZKLPT} constructed APN functions of the form $a\Tr_m^{2m}(bx^{2^i+1})+a^{2^m}\Tr_m^{2m}(cx^{2^s+1})$ on $\F_{2^{2m}}$, $m$ odd, and their case i) ($s=3i$) does not require $3\nmid m$. In Section~\ref{sec:ZKLPT} we write these functions in bivariate form and show (Theorem~\ref{thm:ZKLPT}) that every member of case i) with $q=2^i$ is linearly equivalent to $F_{\alpha,q}$ for an explicit admissible $\alpha$. Hence Theorem~\ref{thmA} gives a bivariate proof of the APN property of that family, and Theorems~\ref{thmB} and~\ref{thmC} determine its Walsh spectrum and its number of CCZ-classes, the latter confirming for case i) a conjecture of~\cite{ZKLPT}.

The second family that we analyse has been recently introduced by
Helleseth, Ichanska and Kaleyski~\cite{HIK}. They perturb the BHK quadrinomials (\cite{BHK}) by Frobenius conjugates of the relative norm. Their family $F_1$ is the first infinite APN family obtained by switching a non-power family. In bivariate form, $F_1$ is the Li--Zhou--Li--Qu function~\cite{LZLQ} plus $(\Tr(xy),0)$ (Proposition~\ref{prop:HIKbiv}), where $\Tr$ denotes the absolute trace function from $\F_{2^m}$ to $\F_2$. Ichanska and Kaleyski~\cite{IK} independently obtained this description: in their terminology (we add the superscript $\mathrm{IK}$ to their notation, to avoid clashes with ours) $F_1$ is the extended $(2,m-1)$-biprojective function $\IF_1=[(1,0,1,1)^*_2,(1,0,1,1)^*_{m-1}]$, which they prove to be APN for every $m$ with $3\nmid m$, odd or even~\cite[Theorems 5 and 6]{IK}. Our approach leads to the following extension of the CLV family of~\cite[Theorem~4]{CLV}, which covers also $3\mid m$.

\begin{mainthm}\label{thmD}
Let $m\ge1$ and let $\alpha\in K$ be such that $x^3+x+\alpha$ has no root in $K$. Then
\[
 F^{\mathrm{sw}}_\alpha(x,y)=\bigl(x^3+xy+xy^2+\alpha y^3+\alpha^{-1}\Tr(\alpha xy),\ x^5+xy+\alpha x^2y^2+\alpha x^4y+(1+\alpha)^2xy^4+\alpha y^5\bigr)
\]
is APN on $\F_{2^m}^2$. For $\alpha=1$ ($3\nmid m$) it is linearly equivalent to the function $\IF_1$ of~\cite{IK} and, for $m$ odd, EA-equivalent to the family $F_1$ of~\cite{HIK}.
\end{mainthm}

 Helleseth, Ichanska and Kaleyski also perturbed the second BHK quadrinomial and conjectured that the resulting functions $F_2,F_3$ are APN. Shi, Qu and Li~\cite{SQL} proved this for $m\ge5$ odd with $3\nmid m$. In bivariate form these are the functions $\cG_e$, $e\in\F_2$, of Section~\ref{sec:sql}. Up to linear equivalence, $\cG_0$ and $\cG_1$ are the functions $\IG_s$ and $\IGp_s$ of~\cite{IK} with $s=(m-1)/2$ (Proposition~\ref{prop:IKid}); hence~\cite{SQL} settles parts (a) and (c) of~\cite[Conjecture 2]{IK} for $s=(m-1)/2$ and $3\nmid m$. We show that the quadratic part of $\cG_e$ is $\cF_1$ with $q=\sigma$, and extend these functions as follows.

\begin{mainthm}\label{thmE}
 Let $m\ge 3$ be odd, $s=\frac{m-1}{2}$, $\sigma=2^s$ and $t_s(z)=\sum_{j=0}^{s-1}z^{2^j}$. Let $\alpha\in K$ be such that $x^{\sigma+1}+x+\alpha$ has no root in $K$. For $e\in\F_2$ the function
\[
 \cG_{e,\alpha}(x,y)=\begin{pmatrix}
 x^{\sigma+1}+xy^{\sigma}+\alpha y^{\sigma+1}+\sqrt\alpha\,\bigl(t_s(xy)+e\Tr(xy)\bigr)\\[2pt]
 x^3+(1+\alpha)^{2\sigma}x^2y+\alpha^2xy^2+\alpha^2y^3+\alpha^{\sigma+1}\bigl(xy+\Tr(xy)\bigr)
 \end{pmatrix}
\]
is APN. For $\alpha=1$, which is admissible exactly when $3\nmid m$, this is the result of~\cite{SQL}.
\end{mainthm}

The proof of Theorem~\ref{thmE} rests on one observation. In~\cite{SQL} the hypothesis $3\nmid m$ enters only through the characteristic polynomial of a twisted norm $M\,M^{(\sigma)}\cdots M^{(\sigma^{m-1})}$. For the matrix $M_\alpha=\left(\begin{smallmatrix}0&\alpha\\1&1\end{smallmatrix}\right)$, this polynomial is $X^2+X+1$ \emph{if and only if} $\alpha$ is admissible (Lemma~\ref{lem:twnorm}). After an $\alpha$-dependent rescaling, the derivative equations of $\cG_{e,\alpha}$ become independent of $\alpha$. A self-contained argument, following the strategy of~\cite{SQL}, then shows that they have no nontrivial solution (Appendix~\ref{app:thmE}).

By Theorem~\ref{thmC} (and, according to our computations, also for $F^{\mathrm{sw}}_\alpha$ and $\cG_{e,\alpha}$), the $\alpha$-extensions give functions not covered by the original families only when $3\mid m$. The smallest interesting case is $n=18$. There we compute the differential spectrum of the ortho-derivative~\cite{CCP}, an EA-invariant (hence a CCZ-invariant for quadratic APN functions), for both new families and for a list of known APN functions (Section~\ref{sec:comp}). The extension of $\cF_2$ yields three classes ($k\in\{1,2,4\}$), $F^{\mathrm{sw}}_\alpha$ yields one, and the extension of the Shi--Qu--Li families yields two ($e\in\{0,1\}$). These six classes are pairwise inequivalent. We also compare them with every known infinite family of APN functions defined on $\F_2^{18}$. The functions $F^{\mathrm{sw}}_\alpha$ and $\cG_{e,\alpha}$ are inequivalent to all of them, so they give three new CCZ-classes, while the three classes of the extension of $\cF_2$ are those of case i) of~\cite[Theorem 2]{ZKLPT}, in accordance with Theorem~\ref{thm:ZKLPT} (Corollary~\ref{cor:n18}).

The computational searches of~\cite{IK} over extended biprojective functions find no APN function among $\IG_s,\IGp_s$ for $m\in\{6,9\}$~\cite[Sec.~8]{IK}, in accordance with the condition $3\nmid m$. Our families provide members for these values of $m$: for $m=9$ the $\alpha$-analogues of $\IG_1=\IF_0$, $\IGp_1=\IF_1$ (namely the family of~\cite[Theorem~4]{CLV} and $F^{\mathrm{sw}}_\alpha$) and of $\IG_4,\IGp_4$ (namely $\cG_{0,\alpha},\cG_{1,\alpha}$), and for $m=6$ the same two families with $s=1$. For $m=6$, all admissible $\alpha$ give the same ortho-derivative spectrum for $F^{\mathrm{sw}}_\alpha$, different from that of the family of~\cite[Theorem~4]{CLV} (Remark~\ref{rem:sw}).


\paragraph{Organisation.}
Section~\ref{sec:prel} collects preliminaries. Theorem~\ref{thmA} is proved in Section~\ref{sec:F2}, Theorem~\ref{thmB} in Section~\ref{sec:walsh} and Theorem~\ref{thmC} in Section~\ref{sec:equiv}. Section~\ref{sec:ZKLPT} identifies the extension of $\cF_2$ with case i) of~\cite[Theorem 2]{ZKLPT}. Section~\ref{sec:HIK} treats the switching family of Helleseth, Ichanska and Kaleyski and proves Theorem~\ref{thmD}. Section~\ref{sec:sql} treats the Shi--Qu--Li families $\cG_0,\cG_1$ and reduces Theorem~\ref{thmE} to a statement about $2\times2$ matrices, which is proved in Appendix~\ref{app:thmE}. Section~\ref{sec:comp} contains the computations for $n=18$, and Section~\ref{sec:open} lists open problems. Appendix~\ref{app:symb} lists the ortho-derivative spectra of the Taniguchi functions on $\F_2^{18}$.

\section{Preliminaries}\label{sec:prel}

\subsection{Notation}
Let $m$ be a positive integer. We denote by $K=\F_{2^m}$ the finite field with $2^m$ elements, and by $K^*=K\setminus\{0\}.$

For $\ell | m$, we denote by $\Tr_\ell^m : \F_{2^m} \to \F_{2^\ell}$ the trace function 
$\Tr_\ell^m(x)=\sum_{i=0}^{m/\ell-1}x^{2^{\ell i}}$. $\Tr_1^m$ is called the absolute trace and we will denote it by $\Tr$. For $q=2^k$, with $k\ge1$, a \emph{$q$-biprojective polynomial} is
\[
 (a,b,c,d)_q:=ax^{q+1}+bx^qy+cxy^q+dy^{q+1}\in K[x,y],
\]
and $[f,g]$ denotes the function $(x,y)\mapsto(f(x,y),g(x,y))$. For a matrix $Y$ over $K$ and a field automorphism $\tau$, $Y^{(\tau)}$ is obtained by applying $\tau$ to each entry. We write $\phi_{q,\alpha}(x)=x^{q+1}+x+\alpha$. We call $\alpha$ \emph{admissible} (for $q$) if $\phi_{q,\alpha}$ has no root in $K$; such $\alpha$ exist whenever $\gcd(k,m)=1$~\cite{Bluher}.

\subsection{G{\"o}lo{\u{g}}lu's criterion}
For a pair $F=[f,g]=[(a_0,b_0,c_0,d_0)_q,(a_1,b_1,c_1,d_1)_r]$ define
\begin{align*}
E^0_f&=b_0x^q+c_0x+d_0(y^q+y), & E^0_g&=b_1x^r+c_1x+d_1(y^r+y),\\
E^\infty_f&=a_0(x^q+x)+c_0y^q+b_0y, & E^\infty_g&=a_1(x^r+x)+c_1y^r+b_1y,
\end{align*}
and, for $u\in K^*$,
\begin{align*}
E^u_f&=f(u,1)(x^q+x)+(c_0u+d_0)y^q+(b_0u^q+d_0)y,\\
E^u_g&=g(u,1)(x^r+x)+(c_1u+d_1)y^r+(b_1u^r+d_1)y.
\end{align*}

\begin{lemma}[{\cite[Lemma IV.1]{Gologlu}}]\label{lem:criterion}
$F$ is APN if and only if, for every $u\in K\cup\{\infty\}$, the system $E^u_f=E^u_g=0$ has exactly two solutions $(x,y)\in K^2$.
\end{lemma}

\subsection{Projective and linearized polynomials}

\begin{lemma}[{\cite[Lemma 1]{CLV}}]\label{lem:CLV1}
Let $\gcd(k,m)=1$ and $q=2^k$.
\begin{enumerate}[label=(\roman*)]
\item $\phi_{q,\alpha}$ has no root in $K$ if and only if $\alpha^qx^{q+1}+x+\alpha$ has no root in $K$.
\item $ax^{q+1}+bx+c$ has no root in $K$ if and only if $ax^{q^2}+bx^q+cx$ permutes $K$.
\item If $\phi_{q,\alpha}$ has no root and $\ell_1\ell_4+\ell_2\ell_3\ne0$, then $(\ell_1x+\ell_2)^{q+1}\phi_{q,\alpha}\bigl(\frac{\ell_3x+\ell_4}{\ell_1x+\ell_2}\bigr)$ has no root in $K$.
\end{enumerate}
\end{lemma}

\begin{lemma}[Hilbert's Theorem 90]\label{lem:trace}
If $\gcd(k,m)=1$, then $x^q+x=c$ has two solutions in $K$ when $\Tr(c)=0$, and none when $\Tr(c)=1$.
\end{lemma}

\begin{lemma}\label{lem:theta}
Let $\gcd(k,m)=1$, $\alpha$ admissible, and $\ell(z)=\alpha^qz^{q^2}+z^q+\alpha z$. Then $\ell$ permutes $K$. The unique $\theta\in K$ with $\ell(\theta)=1$ satisfies $\Tr(\theta)=\Tr(1)$.
\end{lemma}
\begin{proof}
$\ell$ is a permutation by Lemma~\ref{lem:CLV1}(i),(ii). The affine polynomial $\ell(z)+1$ is the polynomial $F_a$, $a=\alpha$, of Helleseth and Kholosha \cite{HK}. They show that it vanishes at an explicit element $R(a^{-1})$ (with $R$ defined as in \cite[Sec. 2]{HK}) when $\gcd(k,m)=1$, and that $\Tr(R(a^{-1})+1)=0$ whenever $x^{2^k+1}+x+a$ has no root in $K$~\cite[Lemma 2 and Theorem 1]{HK}. Since $\ell$ is bijective, $\theta=R(\alpha^{-1})$.
\end{proof}

For $q=2$ we have $\theta=\alpha^{-1}$, and Lemma~\ref{lem:theta} reduces to Williams' criterion for cubics~\cite[Lemma 3]{CLV}.

\subsection{A group action on biprojective polynomials}
For $M=\left(\begin{smallmatrix}c_1&c_2\\c_3&c_4\end{smallmatrix}\right)\in\GL(2,K)$ and a biprojective polynomial $P$, put $(P\circ M)(x,y)=P(c_1x+c_2y,c_3x+c_4y)$. For $P=(a,b,c,d)_r$ let $\Delta(P)=ad+bc$. A direct computation gives
\begin{equation}\label{eq:det}
 \Delta(P\circ M)=\det(M)^{r+1}\Delta(P),\qquad \Delta(sP)=s^2\Delta(P)\quad(s\in K).
\end{equation}

Since $P(\lambda x,\lambda y)=\lambda^{r+1}P(x,y)$ for $\lambda\in K$, the zeros of an $r$-biprojective polynomial $P$ different from $(0,0)$ form a union of lines through the origin, i.e.\ points $(x:y)$ of the projective line $\mathbb P^1(K)$; we call them \emph{projective roots} of $P$. Since the points of $\mathbb P^1(K)$ are $(1:0)$ and $(x:1)$, $x\in K$, the polynomial $P$ has no projective root if and only if $P(1,0)\ne0$ and $P(x,1)$ has no root in $K$. For instance, $(1,0,1,\alpha)_r$ has no projective root if and only if $\alpha$ is admissible. Let $\mathcal P_r$ be the set of $r$-biprojective polynomials without projective roots.

\begin{proposition}[{\cite[Lemma B.2]{GK}, \cite[Prop.~2.3]{Kolsch}}]\label{prop:transitive}
Let $P,P'\in\mathcal P_r$.
\begin{enumerate}[label=(\roman*)]
\item There are $M\in\GL(2,K)$ and $a\in K^*$ with $P\circ M=aP'$.
\item For each $c\in K^*$ there are exactly three pairs $(a,M)\in K^*\times\GL(2,K)$ with $P\circ M=aP$ and $\det M=c$. In particular, there are $3(2^m-1)$ such pairs in total.
\end{enumerate}
\end{proposition}

In~\cite{GK,Kolsch} this is stated as transitivity of an action of $K^*\times\GL(2,K)$ on $\mathcal P_r$, together with the size of the stabilisers. There $M$ acts by the row substitution $(x\ y)\mapsto(x\ y)M$, i.e.\ by $P\mapsto P\circ M^{\mathsf T}$ in our notation, and the scalar multiplies the polynomial. Replacing $(a,M)$ by $(a^{-1},M^{\mathsf T})$, a bijection preserving $\det M$, gives the statement above.

Let $f_\alpha=(1,0,1,\alpha)_q$ and $h_\alpha=(1,\alpha,(1+\alpha)^q,\alpha)_{q^2}$. So $[f_\alpha,h_\alpha]$ is the CLV extension of $\cF_1$~\cite[Theorem 3]{CLV}. Note $\Delta(f_\alpha)=\alpha$ and $\Delta(h_\alpha)=\alpha^{q+1}$.

\begin{lemma}[{\cite[Lemma 2.1]{Kolsch}}]\label{lem:Kolsch}
If $f_{\alpha_1}\circ M=a\,f_{\alpha_2}$ with $a\in K^*$ and $M\in\GL(2,K)$, then $h_{\alpha_1}\circ M=b\,h_{\alpha_2}$ for a unique $b\in K^*$.
\end{lemma}

\begin{theorem}[{\cite{KKK}, see \cite[Thm.~4.2]{Kolsch}}]\label{thm:KKK}
Let $n$ be even and $F$ a quadratic APN function on $\F_2^n$ with $F(0)=0$. If every nonzero element of the image of $F$ has at least three preimages, then $F$ is $3$-to-$1$, $F^{-1}(0)=\{0\}$, and $F$ has the classical Walsh spectrum.
\end{theorem}

\subsection{Determinantal quadratic forms}
Sections~\ref{sec:F2}--\ref{sec:equiv} work with G{\"o}lo{\u{g}}lu's criterion (Lemma~\ref{lem:criterion}). The families of Sections~\ref{sec:HIK} and~\ref{sec:sql} are not biprojective, since they contain a term $R(xy)$ with $R$ an $\F_2$-linear map, such as $\Tr(xy)$ or $t_s(xy)$. Lemma~\ref{lem:criterion} does not apply to them. For these families we write the biprojective part in determinantal form, following~\cite{SQL}. This has three advantages.
\begin{itemize}
\item The derivative of a determinantal form in direction $A$ at $X$ is a trace of a twisted conjugate $P^{-1}NP^{(2^r)}$, where $P=(A\;X)$ (Lemma~\ref{lem:deriv}(i)). The derivative of $R(xy)$ only depends on $T=\det P$ (Lemma~\ref{lem:deriv}(ii)). So the APN condition becomes a system of equations for one matrix $S=P^{-1}NP^{(2^r)}$ and the scalar $T$.
\item Admissibility of $\alpha$ is a property of the twisted conjugacy class of $M_\alpha$, namely that $v\mapsto M_\alpha v^{(2^r)}$ preserves no $K$-line (Lemmas~\ref{lem:invline2} and~\ref{lem:twnorm}). This property passes to every $S$ in the class.
\item This is exactly how the condition $3\nmid m$ enters for $\alpha=1$: the matrix $M_1=\left(\begin{smallmatrix}0&1\\1&1\end{smallmatrix}\right)$ has order $3$.
\end{itemize}

For $X=\binom xy\in K^2$, a $2\times2$ matrix $N$ over $K$ and $r\ge0$, put $\varphi_{N,r}(X)=\det(X,NX^{(2^r)})$. Writing $N=\left(\begin{smallmatrix}n_1&n_2\\n_3&n_4\end{smallmatrix}\right)$ gives
\[
 \varphi_{N,r}=(n_3,n_1,n_4,n_2)_{2^r},\qquad\text{i.e.}\qquad (a,b,c,d)_{2^r}=\varphi_{N,r}\ \text{ with }\ N=\begin{pmatrix}b&d\\a&c\end{pmatrix}.
\]
So every biprojective polynomial is determinantal, and $\Delta\bigl((a,b,c,d)_{2^r}\bigr)=ad+bc=\det N$. For instance, $\varphi_{M_\alpha,r}=(1,0,1,\alpha)_{2^r}$ for $M_\alpha=\left(\begin{smallmatrix}0&\alpha\\1&1\end{smallmatrix}\right)$.

For a function $F$ on $K^2$ and $A\in K^2$ we write
\[
 D_AF(X)=F(X+A)+F(X)+F(A)+F(0).
\]
If $F$ is quadratic, $D_AF$ is $\F_2$-linear in $X$ and $D_AF(0)=D_AF(A)=0$. Hence $F$ is APN if and only if, for every $A\ne0$, the only zeros of $D_AF$ are $X\in\{0,A\}$. Below, $\tr$ denotes the trace of a $2\times2$ matrix, $\adj$ its adjugate, and $\Tr$ the absolute trace of $K$.

Let $A=\binom{a_1}{a_2}\ne0$, $X=\binom xy\in K^2$, $P=(A\;X)$ the matrix with columns $A,X$, and $T=\det P=a_1y+a_2x$.

\begin{lemma}\label{lem:deriv}
\begin{enumerate}[label=(\roman*)]
\item $D_A\varphi_{N,r}(X)=\det(A,NX^{(2^r)})+\det(X,NA^{(2^r)})$, and if $T\ne0$ this equals $T\,\tr(P^{-1}NP^{(2^r)})$.
\item $D_A[R(xy)](X)=R(T)$ for every $\F_2$-linear $R\colon K\to K$.
\end{enumerate}
\end{lemma}
\begin{proof}
(i) The first identity follows from the bilinearity of $\det$ and the additivity of $V\mapsto V^{(2^r)}$. For the second, $P^{-1}=T^{-1}\left(\begin{smallmatrix}y&x\\a_2&a_1\end{smallmatrix}\right)$, and for $V\in K^2$ we have $\det(X,V)=(y\ x)V$ and $\det(A,V)=(a_2\ a_1)V$. Hence
\[
 T\,\tr(P^{-1}NP^{(2^r)})=(y\ x)NA^{(2^r)}+(a_2\ a_1)NX^{(2^r)}=\det(X,NA^{(2^r)})+\det(A,NX^{(2^r)}).
\]
This is~\cite[(13)]{SQL}. (ii) holds because $(x+a_1)(y+a_2)+xy+a_1a_2=a_1y+a_2x=T$.
\end{proof}

\subsection{Equivalence}

\begin{definition}\label{def:equiv}
Two functions $F,G\colon\mathbb{F}_{2^n}\to\mathbb{F}_{2^n}$ are called
\begin{enumerate}[label=(\roman*)]
\item \emph{CCZ-equivalent}, if there exists an affine permutation
\[
 \mathcal{A}\colon (x,y)\mapsto
 \begin{pmatrix} L_1 & L_2\\ L_3 & L_4\end{pmatrix}
 \begin{pmatrix} x\\ y\end{pmatrix}
 +\begin{pmatrix} u\\ v\end{pmatrix}
\]
of $\mathbb{F}_{2^n}\times\mathbb{F}_{2^n}$ such that $\mathcal{A}(\Gamma_F)=\Gamma_G$;
\item \emph{extended affine equivalent} (\emph{EA-equivalent}), if $F$ and $G$ are CCZ-equivalent with $L_2=0$;
\item \emph{extended linear equivalent} (\emph{EL-equivalent}), if $F$ and $G$ are EA-equivalent with $(u,v)=(0,0)$;
\item \emph{affine equivalent}, if $F$ and $G$ are EA-equivalent with $L_2=L_3=0$;
\item \emph{linear equivalent}, if $F$ and $G$ are affine equivalent with $(u,v)=(0,0)$.
\end{enumerate}
EA-equivalence between $F,G$ can be written equivalently as $L_3(x)+L_4(F(x))+v'=G(L_1(x)+u)$ for some constant $v'$, which is readily checked from the definition; EL-equivalence is the case $u=v'=0$.
\end{definition}
For quadratic APN functions, CCZ-equivalence coincides with EA-equivalence~\cite{Yoshiara}.

Deciding whether two given functions are CCZ-equivalent is in general a difficult problem: a direct test amounts to searching for an affine permutation of $\F_2^{2n}$ mapping one graph onto the other, which is infeasible for the dimensions considered here. One therefore uses \emph{invariants}, that is, quantities that are preserved by CCZ-equivalence (or by EA-equivalence, for quadratic APN functions): if two functions have different invariants, they are inequivalent. Examples are the extended Walsh spectrum, the differential spectrum and the $\Gamma$-rank; see~\cite{Kal} for a survey. For quadratic APN functions a particularly discriminating invariant is obtained from the ortho-derivative~\cite{CCP}, which we now recall.

Let $F$ be a quadratic APN function on $\F_2^n$. For $a\ne0$, the map $x\mapsto F(x)+F(x+a)+F(a)+F(0)$ is $\F_2$-linear with kernel $\{0,a\}$, so its image is a hyperplane of $\F_2^n$. Fix a nondegenerate symmetric bilinear form $\langle\cdot,\cdot\rangle$ on $\F_2^n$ (we use the dot product of coefficient vectors). The \emph{ortho-derivative} of $F$ is the map $\pi_F\colon\F_2^n\to\F_2^n$ with $\pi_F(0)=0$ and, for $a\ne0$, $\pi_F(a)$ the unique nonzero vector with
\[
 \langle\pi_F(a),F(x)+F(x+a)+F(a)+F(0)\rangle=0\quad\text{for all }x\in\F_2^n .
\]
For $a\ne0$ and $b\in\F_2^n$ put $\delta_\pi(a,b)=\#\{x\in\F_2^n:\pi_F(x+a)+\pi_F(x)=b\}$. The \emph{ortho-derivative differential spectrum} of $F$ is the multiset
\[
 \mathcal D(F)=\bigl\{\!\!\bigl\{\delta_\pi(a,b):a\ne0,\ b\in\F_2^n\bigr\}\!\!\bigr\},
\]
which we record by the multiplicities $N_c=\#\{(a,b):\delta_\pi(a,b)=c\}$, written $c{:}N_c$ or $c^{N_c}$. It does not depend on the choice of the bilinear form, and it is invariant under EA-equivalence~\cite{CCP}, hence under CCZ-equivalence of quadratic APN functions~\cite{Yoshiara}. So two quadratic APN functions with different spectra are CCZ-inequivalent. The converse does not hold in general, but in practice the invariant separates almost all known CCZ-classes~\cite{CCP,IK}.
\subsection{EL-equivalence of biprojective APN}
G{\"o}lo{\u{g}}lu and K{\"o}lsch~\cite{GK} study EL-equivalences of biprojective APN functions $F$ via the group $\mathrm{Aut}_{\mathrm{EL}}(F)$. This is the group of $\gamma=\left(\begin{smallmatrix}M&0\\N&L\end{smallmatrix}\right)$ with $F(Mv)=LF(v)+Nv$. Let $F=[f,g]$ be $(q,r)$-biprojective, $q=2^k$, $r=2^l$. For $a\in K^*$ we have $F(ax,ay)=\bigl(a^{q+1}f(x,y),a^{r+1}g(x,y)\bigr)$, so
\[
 \zeta_a=\begin{pmatrix}aI_2&0\\0&\mathrm{diag}(a^{q+1},a^{r+1})\end{pmatrix}\in\mathrm{Aut}_{\mathrm{EL}}(F),
\]
where $aI_2$ denotes $(x,y)\mapsto(ax,ay)$. The elements $\zeta_a$ form a cyclic subgroup $Z=\{\zeta_a:a\in K^*\}$ of order $2^m-1$~\cite[Lemma 4.5]{GK}. Following K{\"o}lsch~\cite[Sec.~3]{Kolsch}, we denote by $C_F$ the centraliser of $Z$ in $\mathrm{Aut}_{\mathrm{EL}}(F)$.

Now let $m>2$, $m\ne6$, and let $p$ be a primitive prime divisor of $2^m-1$, i.e.\ a prime dividing $2^m-1$ but not $2^j-1$ for $1\le j<m$; it exists by Zsigmondy's theorem. The criterion~\cite[Theorem~4.8]{GK} is the following. Let $F$ and $G$ be $(2^{k_1},2^{l_1})$- and $(2^{k_2},2^{l_2})$-biprojective APN functions, with $k_1,l_1\not\equiv m/2$ and $k_1\not\equiv\pm l_1\pmod m$, and assume
\begin{itemize}
\item[(C)] $p$ does not divide the index $[C_F:Z]$.
\end{itemize}
If $F$ and $G$ are EA-equivalent, then $\{k_1,l_1\}\equiv\{\pm k_2,\pm l_2\}$ modulo $m$, with the signs chosen independently.

\begin{remark}\label{rem:CF}
In~\cite{GK}, condition (C) is stated for the centraliser $C'_F$ of the subgroup $Z_P=\{\zeta_a:a\in P\}$, where $P$ is the Sylow $p$-subgroup of $K^*$. Clearly $C_F\le C'_F$. If moreover $k,l\not\equiv0$ and $k\not\equiv\pm l\pmod m$, the two groups coincide. Indeed, let $\gamma=\left(\begin{smallmatrix}M&0\\N&L\end{smallmatrix}\right)\in C'_F$. Then $M$ has entries in $K$ by~\cite[Lemma 4.7(b)]{GK}, and comparing degrees in $F\circ M=L\circ F+N$ gives $N=0$ and $L=\mathrm{diag}(l_1,l_2)$ with $l_1,l_2\in K^*$~\cite[proof of Lemma A.1]{GK}. Such a $\gamma$ commutes with every $\zeta_a$, $a\in K^*$. Hence (C) has the same meaning for both conventions, as used in~\cite[Theorem~3.4]{Kolsch}.
\end{remark}

\section{The extension of $\cF_2$: proof of Theorem~\ref{thmA}}\label{sec:F2}

\subsection{Notation and identities}
Let $Q=q^3$. For $u\in K$ put
\begin{align*}
f_u&=u^{q+1}+u+\alpha, \qquad g_u=Au^{Q+1}+\alpha u^Q+Cu+D,\\
h_u&=u^{q^2+1}+\alpha u^{q^2}+(\alpha^q+1)u+\alpha,\\
\Lambda_u(y)&=\alpha f_u^{2q}y+h_u^2y^q+\alpha^qf_u^2y^{q^2}.
\end{align*}
These are $f_\alpha(u,1)$, $g(u,1)$ and $h_\alpha(u,1)$. Since $\alpha$ is admissible, $f_u\ne0$ for all $u$.

\begin{lemma}\label{lem:Lambda}
Let $\gcd(k,m)=1$, $\alpha$ admissible and $u\in K$.
\begin{enumerate}[label=(\roman*)]
\item $\Phi_u(y)=f_uy^{q+1}+h_uy+\alpha f_u^q$ has no root in $K$.
\item $\Lambda_u$ permutes $K$.
\item If $m$ is odd, then $h_u\ne0$.
\end{enumerate}
\end{lemma}
\begin{proof}
(i) Expanding shows
\[
 \Phi_u(y)=(y+(u+1)^q)^{q+1}\phi_{q,\alpha}\Bigl(\frac{uy+\alpha}{y+(u+1)^q}\Bigr).
\]
The relevant determinant is $u(u+1)^q+\alpha=f_u\ne0$, so Lemma~\ref{lem:CLV1}(iii) applies.

(ii) Letting $w^2=\alpha z$ we have $\Phi_u(w)^2=\alpha(\alpha^qf_u^2z^{q+1}+h_u^2z+\alpha f_u^{2q})$. So the polynomial in brackets has no root, and $\Lambda_u(y)=y\cdot(\alpha^qf_u^2y^{(q-1)(q+1)}+h_u^2y^{q-1}+\alpha f_u^{2q})$ vanishes only at $y=0$, because $y\mapsto y^{q-1}$ permutes $K^*$ ($\gcd(q-1,2^m-1)=1$).

(iii) Suppose that $h_u=0$. Then, $\Phi_u(y)=f_u(y^{q+1}+\alpha f_u^{q-1})$, and this has a root, since $\gcd(q+1,2^m-1)=1$ for $m$ odd, contradicting (i).
\end{proof}

\begin{lemma}\label{lem:identities}
The following are polynomial identities in $u,\alpha$, valid for every $q=2^k$:
\begin{align}
 f_u(u+1)^{q^2}+f_u^q\,u&=h_u, \label{eq:C}\\
 f_u(Au^Q+C)+g_u(u+1)^q&=\alpha h_u^q, \label{eq:J1}\\
 f_u^{q^2}(Au+\alpha)+g_uu^{q^2}&=\alpha^{q^2}h_u, \label{eq:J2}\\
 g_uf_u^q&=h_u^{q+1}+\alpha^qf_u^{q^2+1}. \label{eq:J3}
\end{align}
Moreover, letting $\ell$ as in Lemma~\ref{lem:theta}, if $\ell(\theta)=1$ and $y_u=\theta u^2+u+\alpha\theta^q$, then
\begin{align}
 \Lambda_u(y_u)&=f_u^{q+1}h_u, \label{eq:J4}\\
 u\,y_u^q+(u+1)^qy_u&=f_u\bigl(\theta^q+\theta u+(\theta u)^q\bigr). \label{eq:J5}
\end{align}
\end{lemma}
\begin{proof}
We use $A+1=\alpha^q$, $A+C=\alpha^{q^2}$, $\alpha+D=\alpha^{q^2+1}$ and $\alpha C+D=\alpha^{q+1}$.

\eqref{eq:C}: this is the equality in ~\cite[p.~9]{CLV}.

\eqref{eq:J1}: the left-hand side expands to $\alpha u^{Q+q}+\alpha(A+1)u^Q+Du^q+(\alpha C+D)=\alpha h_u^q$.

\eqref{eq:J2}: the left-hand side expands to $(A+C)u^{q^2+1}+(\alpha+D)u^{q^2}+A\alpha^{q^2}u+\alpha^{q^2+1}=\alpha^{q^2}h_u$.

\eqref{eq:J5}: the difference of the two sides is $u(\ell(\theta)+1)=0$.

\eqref{eq:J3} and~\eqref{eq:J4} follow by direct expansion. Here, writing $u_j=u^{q^j}$, $\alpha_j=\alpha^{q^j}$ and $\theta_j=\theta^{q^j}$, both sides are polynomials in these elements with ordinary exponents (for instance $f_u^{\,q}=u_2u_1+u_1+\alpha_1$ and $u^{Q+1}=u_3u_0$), so the expansion is an ordinary computation in $K$ and does not involve exponents depending on $q$. In~\eqref{eq:J4}, $\theta_2$ and $\theta_3$ are reduced via $\alpha_1\theta_2=1+\theta_1+\alpha_0\theta_0$ (that is, $\ell(\theta)=1$) and its $q$-th power $\alpha_2\theta_3=1+\theta_2+\alpha_1\theta_1$.
\end{proof}

\begin{remark}\label{rem:J3}
Homogenising~\eqref{eq:J3} gives the identity in $K[x,y]$
\begin{equation}\label{eq:J3hom}
 g\,f_\alpha^{\,q}=h_\alpha^{\,q+1}+\alpha^qf_\alpha^{\,q^2+1},\qquad g=(A,B,C,D)_{q^3}.
\end{equation}
So the right part of $F_\alpha$ is determined by the CLV extension $[f_\alpha,h_\alpha]$ of $\cF_1$. This identity drives Sections~\ref{sec:walsh} and~\ref{sec:equiv}.
\end{remark}

\subsection{The polynomial $R$}
Let
\[
 R(z)=\alpha^{q^3}z^{q^3}+(1+\alpha)^{q^2}(z^{q^2}+z^q)+\alpha^qz,\qquad \ell'(z)=\alpha^{q^2}z^{q^2}+z^q+\alpha^qz=\ell(z^{1/q})^q .
\]
Comparing coefficients gives $R=\ell'^q+\ell'$. Hence $R(z)=0$ if and only if $\ell(z^{1/q})\in\{0,1\}$, if and only if $z\in\{0,\theta^q\}$. Since $\Tr(\theta^q)=\Tr(1)=1$ for $m$ odd,
\begin{equation}\label{eq:R}
 R(z)=0\ \text{ and }\ \Tr(z)=0\ \Longrightarrow\ z=0 .
\end{equation}

\subsection{Proof of Theorem~\ref{thmA}}
We verify Lemma~\ref{lem:criterion} for $F_\alpha=[(1,0,1,\alpha)_q,(A,B,C,D)_Q]$.

\emph{Case $u=0$.} Here $E^0_f=x+\alpha(y^q+y)$ and $E^0_g=\alpha x^Q+Cx+D(y^Q+y)$. Put $s=y^q+y$, so that $\Tr(s)=0$ and $x=\alpha s$. Since $y^Q+y=s+s^q+s^{q^2}$, we get $E^0_g=\alpha^{Q+1}s^Q+D(s^{q^2}+s^q)+(\alpha C+D)s=\alpha R(s)$. By~\eqref{eq:R}, $s=0$, so the solutions are $(0,0)$ and $(0,1)$.

\emph{Case $u=\infty$.} Here $E^\infty_f=x^q+x+y^q$ and $E^\infty_g=A(x^Q+x)+Cy^Q+\alpha y$. Put $z=x^q+x=y^q$, so that $\Tr(z)=0$. Raising $E^\infty_g$ to the power $q$ gives $(A^q+C^q)z^{q^3}+A^q(z^{q^2}+z^q)+\alpha^qz=R(z)$, since $A^q+C^q=\alpha^{q^3}$. Hence $z=0$, so $y=0$ and $x\in\F_2$.

\emph{Case $u\in K^*$.} Apply the substitution $x\mapsto x+y$, $y\mapsto u^{-1}y$. Using $f_u+u+\alpha=u^{q+1}$, $f_u+\alpha=u(u+1)^q$, $g_u+Cu+D=u^Q(Au+\alpha)$ and $g_u+\alpha u^Q+D=u(Au^Q+C)$, the system becomes
\begin{align}
 f_u(x^q+x)&=L(y):=uy^q+(u+1)^qy,\label{eq:2}\\
 g_u(x^Q+x)&=M(y):=(Au+\alpha)y^Q+(Au^Q+C)y.\label{eq:3}
\end{align}
Given~\eqref{eq:2}, put $z=x^q+x=L(y)/f_u$. Then $x^Q+x=z+z^q+z^{q^2}$, so~\eqref{eq:3} is equivalent to $T_u(y)=0$, where
\[
 T_u(y)=f_u^{q^2+q+1}M(y)+g_u\bigl(f_u^{q^2+q}L(y)+f_u^{q^2+1}L(y)^q+f_u^{q+1}L(y)^{q^2}\bigr).
\]
By~\eqref{eq:J1}, \eqref{eq:C}, the $q$-th power of~\eqref{eq:C}, and~\eqref{eq:J2},
\[
 T_u(y)=\alpha f_u^{q^2+q}h_u^q\,y+g_uf_u^{q^2}h_u\,y^q+g_uf_uh_u^q\,y^{q^2}+\alpha^{q^2}f_u^{q+1}h_u\,y^{q^3}.
\]
Comparing coefficients and using~\eqref{eq:J3} gives
\begin{equation}\label{eq:decomp}
 f_u^q\,T_u(y)=f_u^{q^2}h_u^q\,\Lambda_u(y)+f_uh_u\,\Lambda_u(y)^q .
\end{equation}

Let $y\ne0$ with $T_u(y)=0$. By Lemma~\ref{lem:Lambda}(ii),(iii), $\Lambda_u(y)\ne0$ and $h_u\ne0$. So~\eqref{eq:decomp} gives $\Lambda_u(y)^{q-1}=(f_u^{q+1}h_u)^{q-1}$. Since $\gcd(q-1,2^m-1)=1$, this means $\Lambda_u(y)=f_u^{q+1}h_u$, which by~\eqref{eq:J4} and the bijectivity of $\Lambda_u$ means $y=y_u$. Hence $\Ker T_u=\{0,y_u\}$.

For $y=0$, \eqref{eq:2} has the two solutions $x\in\F_2$. For $y=y_u$, \eqref{eq:J5} gives
\[
 \Tr\bigl(L(y_u)/f_u\bigr)=\Tr(\theta^q)+\Tr\bigl(\theta u+(\theta u)^q\bigr)=\Tr(\theta)=1,
\]
so~\eqref{eq:2} has no solution by Lemma~\ref{lem:trace}. Thus every system has exactly two solutions. \qed

\begin{remark}\label{rem:F2gcd}
The hypothesis $\gcd(3k,m)=1$ of~\cite{Gologlu} was needed there to control $\Ker(x^{q^3}+x)$ in the cases $u\in\{0,\infty\}$. Here those cases are handled by the factorisation $R=\ell'^q+\ell'$. The hypothesis that $m$ is odd is used for $h_u\ne0$ and for $\Tr(\theta)=1$. For $m\in\{4,6,8\}$ no member of the family is APN. For $\alpha=1$ we have $\theta=1$ and $y_u=u^2+u+1$, in accordance with~\cite[Lemma A.2]{Gologlu}.
\end{remark}

\section{Walsh spectrum: proof of Theorem~\ref{thmB}}\label{sec:walsh}

\begin{lemma}[Transfer]\label{lem:transfer}
Let $\alpha_1,\alpha_2$ be admissible and $M\in\GL(2,K)$ with $f_{\alpha_1}\circ M=af_{\alpha_2}$ and $h_{\alpha_1}\circ M=bh_{\alpha_2}$. Then $g_{\alpha_1}\circ M=b^{q+1}a^{-q}g_{\alpha_2}$. Hence $F_{\alpha_1}\circ M=\mathrm{diag}(a,b^{q+1}a^{-q})F_{\alpha_2}$.
\end{lemma}
\begin{proof}
Let $d=\det M$. By~\eqref{eq:det}, $d^{q+1}\alpha_1=a^2\alpha_2$ and $d^{q^2+1}\alpha_1^{q+1}=b^2\alpha_2^{q+1}$. Eliminating $d$ gives $(b^{q+1}\alpha_2^q)^2=(\alpha_1^qa^{q^2+1})^2$, hence $b^{q+1}\alpha_2^q=\alpha_1^qa^{q^2+1}$. Now compose~\eqref{eq:J3hom} for $\alpha_1$ with $M$:
\[
 (g_{\alpha_1}\circ M)\,a^qf_{\alpha_2}^q=b^{q+1}h_{\alpha_2}^{q+1}+\alpha_1^qa^{q^2+1}f_{\alpha_2}^{q^2+1}=b^{q+1}g_{\alpha_2}f_{\alpha_2}^q .
\]
Cancelling $f_{\alpha_2}^q$ in the domain $K[x,y]$ gives the claim.
\end{proof}

\begin{proof}[Proof of Theorem~\ref{thmB}]
By Proposition~\ref{prop:transitive}(ii), there are exactly three pairs $(a,M)$ with $f_\alpha\circ M=af_\alpha$ and $\det M=1$. By~\eqref{eq:det}, $a^2=1$, so $a=1$. By Lemma~\ref{lem:Kolsch}, $h_\alpha\circ M=bh_\alpha$ with $b^2\alpha^{q+1}=\alpha^{q+1}$, so $b=1$. Lemma~\ref{lem:transfer} then gives $F_\alpha\circ M=F_\alpha$.

These $M$ form a group of order $3$, say $\{I,M_0,M_0^2\}$. The minimal polynomial of $M_0$ divides $X^3+1$ and is neither $X+1$ nor divisible by $(X+1)^2$. It cannot be $(X+1)(X+\omega)$ with $\omega\in\F_4\setminus\F_2$, because $\F_4\not\subseteq K$ for $m$ odd. So it is $X^2+X+1$, which has no root in $K$, and $M_0$ fixes only $0$.

Therefore each $v\ne0$ shares its image with the two other points $M_0v$ and $M_0^2v$. Moreover $F_\alpha(v)=0$ implies $f_\alpha(v)=0$, which implies $v=0$. Indeed, write $v=(x,y)$. If $y=0$, then $f_\alpha(v)=x^{q+1}$, so $x=0$. If $y\ne0$, then $f_\alpha(x,y)=y^{q+1}\phi_{q,\alpha}(x/y)\ne0$, because $\alpha$ is admissible. Hence $0$ is the only preimage of $0$. Theorem~\ref{thm:KKK} now gives the claim. For the nonlinearity, $\max|W|=2^{m+1}$. Every component is then either bent or has Walsh values in $\{0,\pm2^{m+1}\}$, and the fourth-moment characterisation of APN functions shows that exactly two thirds of the nonzero components are bent.
\end{proof}

\begin{remark}
For $\alpha=1$ one can take $M_0(x,y)=(y,x+y)$. The order-$3$ automorphism of $F_\alpha$ coincides with that of the CLV function $[f_\alpha,h_\alpha]$~\cite[Theorem~4.3]{Kolsch}.
\end{remark}

\section{Equivalence: proof of Theorem~\ref{thmC}}\label{sec:equiv}

\begin{proposition}\label{prop:alpha}
For fixed $q$, all $F_{\alpha,q}$ with admissible $\alpha$ are linearly equivalent.
\end{proposition}
\begin{proof}
Given $\alpha_1,\alpha_2$, Proposition~\ref{prop:transitive}(i) provides $(a,M)$ with $f_{\alpha_1}\circ M=af_{\alpha_2}$. Then Lemma~\ref{lem:Kolsch} and Lemma~\ref{lem:transfer} apply.
\end{proof}

Since $\alpha=1$ is admissible exactly when $3\nmid m$, it follows that for $3\nmid m$ every $F_{\alpha,q}$ is linearly equivalent to a member of $\cF_2$.

\begin{proposition}\label{prop:qbar}
Let $\bar q=2^{m-k}$ and $\beta=\alpha^{\bar q}$. Then
\[
 \bigl(f_{\alpha,q}(x+y,y)^{\bar q},\ g_{\alpha,q}(x+y,y)^{\bar q^3}\bigr)=F_{\beta,\bar q}(x,y).
\]
\end{proposition}
\begin{proof}
We use two rules: $(a,b,c,d)_r(x+y,y)=(a,a+b,a+c,a+b+c+d)_r$, and raising $(a,b,c,d)_r$ to the power $r^{-1}$ gives $(a^{r^{-1}},c^{r^{-1}},b^{r^{-1}},d^{r^{-1}})_{r^{-1}}$.

For the left part, $f^{\bar q}=(1,1,0,\beta)_{\bar q}$, which becomes $(1,0,1,\beta)_{\bar q}$ after the substitution.

For the right part, $g^{\bar q^3}$ becomes, after the substitution, the polynomial with coefficients
\[
 A^{q^{-3}},\quad (A+C)^{q^{-3}},\quad A^{q^{-3}}+\alpha^{q^{-3}},\quad (A+C+\alpha+D)^{q^{-3}}.
\]
Using $A+C=\alpha^{q^2}$ and $A+C+\alpha+D=\alpha^{q^2}(1+\alpha)$, these are the coefficients~\eqref{eq:ABCD} for $(\beta,\bar q)$.
\end{proof}

\begin{lemma}\label{lem:centraliser}
Let $m\ge5$ be odd. Every element of $C_{F_\alpha}$ is of the form $\mathrm{diag}(M,\mathrm{diag}(l_1,l_2))$ with $M\in\GL(2,K)$, and $|C_{F_\alpha}|=3(2^m-1)$. In particular $[C_{F_\alpha}:Z]=3$, and $F_\alpha$ satisfies condition (C).
\end{lemma}
\begin{proof}
$Z$ consists of $\zeta_a=\mathrm{diag}(aI,\mathrm{diag}(a^{q+1},a^{q^3+1}))$ for $a\in K^*$. Let $\gamma=\left(\begin{smallmatrix}M&0\\N&L\end{smallmatrix}\right)$ commute with all $\zeta_a$.

\emph{$M$ is $K$-linear.} It commutes with all scalars.

\emph{$N=0$.} A coordinate of $N$ is $\sum_i(\lambda_ix^{2^i}+\mu_iy^{2^i})$, and commuting forces $2^i\equiv q+1$ (respectively $q^3+1$) modulo $2^m-1$ for every nonzero coefficient. This is impossible: the residues of $2^k+1$ and $2^{3k}+1$ have binary weight $2$, since $3k\not\equiv0\pmod m$ for $m\ge5$, while those of $2^i$ have weight $1$.

\emph{$L$ is diagonal with scalar entries.} Write $L=\left(\begin{smallmatrix}L_1&L_2\\L_3&L_4\end{smallmatrix}\right)$. The maps $a\mapsto a^{q+1}$ and $a\mapsto a^{q^3+1}$ permute $K^*$ for $m$ odd. (For the second note that $\gcd(2^{6k}-1,2^m-1)\mid7$ and $2^{3k}+1\equiv2\pmod7$.) Hence $L_1$ and $L_4$ are $K$-linear. A nonzero monomial $u^{2^i}$ in $L_2$ would require $2^i(2^{3k}+1)\equiv2^k+1\pmod{2^m-1}$, i.e.\ $\{i,i+3k\}\equiv\{0,k\}\pmod m$. Then $2k\equiv0$ or $4k\equiv0\pmod m$, which is impossible. So $L_2=0$, and likewise $L_3=0$.

Thus $\gamma=\left(\begin{smallmatrix}M&0\\0&L\end{smallmatrix}\right)\in C_{F_\alpha}$ if and only if $f_\alpha\circ M=l_1f_\alpha$ and $g\circ M=l_2g$, where $L=\left(\begin{smallmatrix}l_1&0\\0&l_2\end{smallmatrix}\right)$. By Proposition~\ref{prop:transitive}(ii) there are $3(2^m-1)$ pairs $(l_1,M)$ satisfying the first condition. By Lemmas~\ref{lem:Kolsch} and~\ref{lem:transfer}, each of them satisfies the second for a unique $l_2$. Finally, $p\nmid3=2^2-1$ because $m>2$, so (C) holds.
\end{proof}

\begin{proof}[Proof of Theorem~\ref{thmC}]
The first two statements are Propositions~\ref{prop:alpha} and~\ref{prop:qbar}, and the last one was noted after Proposition~\ref{prop:alpha}. Now let $m\ge5$. By Propositions~\ref{prop:alpha} and~\ref{prop:qbar}, if $q'\in\{q,\bar q\}$ then $F_{\alpha,q}$ and $F_{\alpha',q'}$ are equivalent. Conversely, assume they are equivalent.

Since CCZ-equivalence of quadratic APN functions coincides with EA-equivalence~\cite{Yoshiara}, we may assume that they are EA-equivalent. If $3\nmid m$, the claim is~\cite[Theorem~5.1(b)]{GK} for $\cF_2$.

If $3\mid m$, then $m\ge9$. By Lemma~\ref{lem:centraliser}, $[C_F:Z]=3$, which is coprime to every primitive prime divisor $p$ of $2^m-1$ (as $p\nmid2^2-1$ for $m>2$), so condition (C) holds. The exponents satisfy $k,3k\not\equiv m/2$ and $k\not\equiv\pm3k\pmod m$. So~\cite[Theorem~4.8]{GK} applies and gives either $k'\equiv\pm k$ or ($k'\equiv\pm3k$ and $3k'\equiv\pm k$). The second alternative implies $m\mid8k$ or $m\mid10k$, which is impossible.
\end{proof}

\begin{corollary}\label{cor:newF2}
Let $m\ge9$ be odd with $3\mid m$. The functions $F_{\alpha,q}$ are CCZ-inequivalent to the Gold, Carlet and Taniguchi functions and to the CLV extension of $\cF_1$ on $\F_2^{2m}$. ($\cF_1$ and $\cF_2$ require $3\nmid m$, and Zhou--Pott requires $m$ even.)
\end{corollary}
\begin{proof}
By~\cite[Theorem~4.8]{GK}, an equivalence forces the exponent pairs to agree up to signs and order. Comparing $(k,3k)$ with $(k',k')$ (Gold), $(0,k')$ (Carlet) and $(k',2k')$ (Taniguchi, CLV), each case leads to $m$ dividing $2k$, $3k$, $4k$, $5k$ or $7k$. All of these are impossible for $m\ge9$ and $\gcd(k,m)=1$.
\end{proof}

The hexanomial family of Budaghyan and Carlet is equivalent to Carlet's bivariate family~\cite{CBC}. The trinomial and multinomial families of Budaghyan--Carlet, Bracken et al.\ and Duan et al.\ are equivalent to the hexanomials~\cite{BCV}. So Corollary~\ref{cor:newF2} covers these families as well.

\section{Relation with the relative-trace family of Zheng et al.}\label{sec:ZKLPT}

Let $m$ be odd, $n=2m$, $K=\F_{2^m}\subset\F_{2^n}$, and write $\bar z=z^{2^m}$ and $\Tr_m^n(z)=z+\bar z$. Zheng, Kan, Li, Peng and Tang~\cite[Theorem 2]{ZKLPT} proved that
\[
 f_{i,s,a,b,c}(x)=a\Tr_m^n\bigl(bx^{2^i+1}\bigr)+\bar a\Tr_m^n\bigl(cx^{2^s+1}\bigr),\qquad a\in\F_{2^n}\setminus K,\ bc\ne0,\ \gcd(i,n)=1,
\]
is APN in six cases. Case i) is
\[
 s=3i,\qquad b\ \text{not a cube in}\ \F_{2^n},\qquad c\,b^{-(2^{2i}-2^i+1)}\in K^* .
\]
It does not need $3\nmid m$. The aim of this section is the following result.

\begin{theorem}\label{thm:ZKLPT}
Let $m$ be odd, $i$ with $\gcd(i,2m)=1$, $r=2^i$, and let $f=f_{i,3i,a,b,c}$ be as in case i). Let $\omega\in\F_4\setminus\F_2$, put $s=\Tr_m^n(b\omega)/\Tr_m^n(b)$, and let $u\in K$ be defined by $u^r=1+s+s^r$. Then $\alpha=(1+s+s^2)/(u(1+s+s^r))$ is admissible for $r$, and $f$ is linearly equivalent to $F_{\alpha,r}$. In particular, case i) of~\cite[Theorem 2]{ZKLPT} and the extension of $\cF_2$ of Theorem~\ref{thmA} define the same functions up to linear equivalence.
\end{theorem}

Note that $i$ is odd, since $\gcd(i,2m)=1$. Conversely, every $F_{\alpha,q}$, $q=2^k$, is equivalent to some $f$ of case i): take $i=k$ if $k$ is odd and $i=k+m$ otherwise, so that $\gcd(i,2m)=1$ and $2^i$ induces the same map on $K$ as $q$; by Proposition~\ref{prop:alpha} the class does not depend on $\alpha$.

\begin{proof}
\emph{Step 1: the output.} Since $a\notin K$, the map $(u_1,u_2)\mapsto au_1+\bar au_2$ is a $K$-linear bijection $K^2\to\F_{2^n}$. So $f$ is linearly equivalent to $z\mapsto\bigl(\Tr_m^n(bz^{r+1}),\Tr_m^n(cz^{R+1})\bigr)$, $R=r^3$. Replacing $b$, $c$ by multiples in $K^*$ only multiplies the two coordinates by elements of $K^*$.

\emph{Step 2: the bivariate form.} Since $m$ is odd, $\omega\notin K$, so $\{1,\omega\}$ is a basis of $\F_{2^n}$ over $K$; write $z=x+\omega y$ with $x,y\in K$. We have $\omega^2=\omega+1$, $\bar\omega=\omega^2$, and, since $i$ and $3i$ are odd, $\omega^r=\omega^R=\omega^2=\omega+1$ and $\omega^{r+1}=\omega^{R+1}=1$. Hence, for $\beta\in\F_{2^n}$ and $\rho\in\{r,R\}$,
\[
 z^{\rho+1}=x^{\rho+1}+\omega x^\rho y+(\omega+1)xy^\rho+y^{\rho+1},\qquad
 \Tr_m^n(\beta z^{\rho+1})=(T_0,T_1,T_0+T_1,T_0)_\rho,
\]
where $T_0=\Tr_m^n(\beta)$ and $T_1=\Tr_m^n(\beta\omega)$. Moreover, for $\beta=\beta_0+\beta_1\omega$ ($\beta_j\in K$) we have $T_0=\beta_1$ and $T_1=\beta_0+\beta_1$.

\emph{Step 3: normalisation.} If $\Tr_m^n(b)=0$, then $b\in K^*$, which consists of cubes since $\gcd(3,2^m-1)=1$; so $\Tr_m^n(b)\ne0$. By Step 1 we may replace $b$ by $b/\Tr_m^n(b)$, so that $T_0=1$, $T_1=s$, i.e.\ $b=(s+1)+\omega$. We may also replace $c$ by the $K^*$-multiple $c'=b^{r^2}\,b\,\bar b^{\,r}=N(b)^r\,b^{r^2-r+1}$. Since $b^{r^2}=(s^{r^2}+1)+\omega$, $\bar b^{\,r}=(s^r+1)+\omega$, and $\prod_{t}\bigl((t+1)+\omega\bigr)=\prod_t(t+\omega^2)=(1+e_2+e_3)+(e_1+e_2)\omega$ for $t$ running over $s,s^r,s^{r^2}$, where $e_1,e_2,e_3$ are the elementary symmetric functions of $s,s^r,s^{r^2}$, Step 2 gives
\[
 \Tr_m^n(bz^{r+1})=(1,s,1+s,1)_r,\qquad \Tr_m^n(c'z^{R+1})=(S_0,S_1,S_0+S_1,S_0)_R,
\]
with $S_0=e_1+e_2$ and $S_1=1+e_1+e_3$.

\emph{Step 4: the left part.} Let $U=1+s+s^r$ and $p=1+s+s^2$. For $t\in K$ a direct expansion gives the rule
\[
 (a,b,c,d)_r(x+ty,y)=\bigl(a,\ at+b,\ at^r+c,\ at^{r+1}+bt^r+ct+d\bigr)_r ,
\]
which for $t=1$ is the rule used in the proof of Proposition~\ref{prop:qbar}. Hence
\[
 (1,s,1+s,1)_r(x+sy,y)=(1,0,U,p)_r .
\]
This polynomial has no projective root, since $b$ is not a cube: $\Tr_m^n(bz^{r+1})=0$ with $z\ne0$ means $bz^{r+1}\in K^*$, and $z^{r+1}$ and the elements of $K^*$ are cubes. Hence $U\ne0$, since otherwise $x^{r+1}+py^{r+1}$ would have a projective root ($\gcd(r+1,2^m-1)=1$ as $m$ is odd), and $p\ne0$, since otherwise $x^{r+1}+Uxy^r$ would vanish at $(0,1)$. Let $u\in K^*$ with $u^r=U$, and put $M(x,y)=(ux+sy,y)$. Then
\[
 (1,s,1+s,1)_r\circ M=(u^{r+1},0,uU,p)_r=u^{r+1}(1,0,1,\alpha)_r=u^{r+1}f_\alpha,\qquad \alpha=\frac{p}{uU}.
\]
In particular $f_\alpha$ has no projective root, i.e.\ $\alpha$ is admissible for $r$.

\emph{Step 5: the right part.} By the same rule,
\[
 (S_0,S_1,S_0+S_1,S_0)_R\circ M=(A_1u^{R+1},B_1u^R,C_1u,D_1)_R
\]
with $A_1=S_0$, $B_1=sS_0+S_1$, $C_1=s^RS_0+S_0+S_1$ and $D_1=s^{R+1}S_0+s^RS_1+s(S_0+S_1)+S_0$. Let $(A,B,C,D)$ be the coefficients~\eqref{eq:ABCD} of $g_\alpha$ for $q=r$. Since $B=\alpha\ne0$, the two coefficient vectors are proportional as soon as the three $2\times2$ minors involving $B$ vanish. Substituting $\alpha=p/(uU)$, $u^R=U^{r^2}$, $u^{R+1}=uU^{r^2}$, $\alpha^r=p^r/U^{1+r}$ and $\alpha^{r^2}=p^{r^2}/U^{r+r^2}$, the factor $u$ cancels in each minor, and after clearing denominators the three conditions become
\begin{align*}
 S_0\,p\,U^r&=(U^{1+r}+p^r)\,B_1,\\
 B_1\bigl(U^{1+r+r^2}+p^rU^{r^2}+p^{r^2}U\bigr)&=p\,U^r\,C_1,\\
 B_1\bigl(U^{r+r^2}+p^{r^2}\bigr)&=U^r\,D_1 .
\end{align*}
We now verify these identities. Put $s_j=s^{r^j}$ for $j=0,1,2,3$, so that $s_0=s$ and $s_3=s^R$. Since $x\mapsto x^r$ is a field automorphism of $K$,
\[
 \begin{aligned}
 U&=1+s_0+s_1, & U^r&=1+s_1+s_2, & U^{r^2}&=1+s_2+s_3,\\
 p&=1+s_0+s_0^2, & p^r&=1+s_1+s_1^2, & p^{r^2}&=1+s_2+s_2^2,
 \end{aligned}
\]
and $S_0,S_1,B_1,C_1,D_1$ are polynomials in $s_0,\dots,s_3$ with ordinary exponents (at most $2$ in each $s_j$); recall that $e_1,e_2,e_3$ are the elementary symmetric functions of $s_0,s_1,s_2$. So all computations below take place in $K$ with the four elements $s_0,\dots,s_3$; no exponent depending on $r$ is ever expanded, and no coincidences between exponents can occur. Put
\[
 S_0'=S_0^{\,r}=s_1s_2+s_1s_3+s_2s_3+s_1+s_2+s_3 .
\]
We claim:
\begin{align}
 UU^r+p^r&=S_0, \qquad\text{hence}\qquad U^rU^{r^2}+p^{r^2}=S_0', \label{eq:E1}\\
 B_1&=p\,U^r, \label{eq:E2}\\
 C_1&=UU^rU^{r^2}+p^rU^{r^2}+p^{r^2}U, \label{eq:E3}\\
 D_1&=p\,S_0'. \label{eq:E4}
\end{align}
For~\eqref{eq:E1}: $UU^r=1+s_0+s_2+s_0s_1+s_0s_2+s_1s_2+s_1^2$, and adding $p^r=1+s_1+s_1^2$ gives $s_0+s_1+s_2+s_0s_1+s_0s_2+s_1s_2=e_1+e_2=S_0$. The second identity is the image of the first under $x\mapsto x^r$.
For~\eqref{eq:E2}: $s_0S_0=s_0^2+s_0s_1+s_0s_2+s_0^2s_1+s_0^2s_2+e_3$, so
\[
 B_1=s_0S_0+S_1=1+s_0+s_1+s_2+s_0^2+s_0s_1+s_0s_2+s_0^2s_1+s_0^2s_2=(1+s_0+s_0^2)(1+s_1+s_2),
\]
that is, $B_1=pU^r$.
For~\eqref{eq:E3}: by~\eqref{eq:E1}, $UU^rU^{r^2}+p^rU^{r^2}=S_0U^{r^2}=(1+s_3)S_0+s_2S_0$, so the right-hand side of~\eqref{eq:E3} is $(1+s_3)S_0+s_2S_0+p^{r^2}U$. Now
\[
 \begin{aligned}
 s_2S_0&=s_0s_2+s_1s_2+s_2^2+s_0s_1s_2+s_0s_2^2+s_1s_2^2,\\
 p^{r^2}U&=1+s_0+s_1+s_2+s_0s_2+s_1s_2+s_2^2+s_0s_2^2+s_1s_2^2,
 \end{aligned}
\]
whose sum is $1+s_0+s_1+s_2+s_0s_1s_2=S_1$. Hence the right-hand side equals $(1+s_3)S_0+S_1=C_1$.
For~\eqref{eq:E4}: since $s_0S_0=B_1+S_1$, we can regroup $D_1=s_3(s_0S_0+S_1)+s_0S_0+s_0S_1+S_0$ as $D_1=(1+s_3)B_1+(1+s_0)S_1+S_0$. On the other hand, by~\eqref{eq:E1} and~\eqref{eq:E2},
\[
 pS_0'=pU^rU^{r^2}+pp^{r^2}=(1+s_3)\,pU^r+p\bigl(s_2U^r+p^{r^2}\bigr)=(1+s_3)B_1+p\,(1+s_1s_2),
\]
because $s_2U^r+p^{r^2}=s_2+s_1s_2+s_2^2+1+s_2+s_2^2=1+s_1s_2$. Finally
\[
 (1+s_0)S_1+S_0=1+s_0+s_0^2+s_1s_2+s_0s_1s_2+s_0^2s_1s_2=(1+s_0+s_0^2)(1+s_1s_2)=p\,(1+s_1s_2),
\]
which proves~\eqref{eq:E4}.

With~\eqref{eq:E1}--\eqref{eq:E4} the three conditions follow at once, using $U^{1+r}=UU^r$, $U^{r+r^2}=U^rU^{r^2}$ and $U^{1+r+r^2}=UU^rU^{r^2}$: the first becomes $S_0\cdot pU^r=S_0\cdot pU^r$ by~\eqref{eq:E1} and~\eqref{eq:E2}; the second becomes $pU^r\,C_1=pU^r\,C_1$ by~\eqref{eq:E2} and~\eqref{eq:E3}; and the third becomes $pU^r\,S_0'=U^r\,pS_0'$ by~\eqref{eq:E1}, \eqref{eq:E2} and~\eqref{eq:E4}. Hence $(S_0,S_1,S_0+S_1,S_0)_R\circ M=\lambda\,g_\alpha$ for some $\lambda\in K$, and $\lambda\ne0$ because the left-hand side is a nonzero polynomial.

Together, $\bigl(\Tr_m^n(bz^{r+1}),\Tr_m^n(c'z^{R+1})\bigr)\circ M=\mathrm{diag}(u^{r+1},\lambda)\,F_{\alpha,r}$, where $z=x+\omega y$, and the claim follows from Steps 1--3.
\end{proof}

\begin{corollary}\label{cor:ZKLPT}
Let $m$ be odd and $i$ with $\gcd(i,2m)=1$. The functions of case i) of~\cite[Theorem 2]{ZKLPT} are $3$-to-$1$ on $\F_{2^n}^*$ and have the classical Walsh spectrum. For $m\ge5$, the functions with parameters $i$ and $l$ are CCZ-equivalent if and only if $l\equiv\pm i\pmod m$; in particular, case i) gives exactly $\varphi(m)/2$ CCZ-classes.
\end{corollary}
\begin{proof}
By Theorem~\ref{thm:ZKLPT} and Theorems~\ref{thmB} and~\ref{thmC}, since, by Theorem~\ref{thmC}, $F_{\alpha,2^i}$ and $F_{\alpha',2^l}$ are CCZ-equivalent if and only if $2^l\in\{2^i,2^{m-i}\}$ as maps on $K$, that is, $l\equiv\pm i\pmod m$.
\end{proof}

Corollary~\ref{cor:ZKLPT} confirms, for case i), the statement conjectured in~\cite[Sec.~III]{ZKLPT} that two functions of their family are CCZ-equivalent if and only if they have the same parameter $i$ (with $i$ taken up to sign).

\section{The switching family of Helleseth, Ichanska and Kaleyski: proof of Theorem~\ref{thmD}}\label{sec:HIK}

Let $n=2m$ with $m$ odd and $3\nmid m$, $L=\F_{2^n}$, $\bar z=z^{2^m}$, $N(z)=z\bar z$, and let $\beta$ be a primitive element of $\F_4$. Helleseth, Ichanska and Kaleyski~\cite{HIK} start from the BHK quadrinomial $G_1(z)=z^3+\beta z^{2^i+1}+\beta^2\bar z^3+\bar z^{2^i+1}$, with $i=m-2$. They define
\begin{align*}
 F_l(z)&=G_1(z)+\beta N(z)+\beta^2N(z)^{2^{m-2}}+\beta^2N(z)^{2^{m-1}},\\
 F_1(z)&=G_1(z)+\beta\sum_{j=1}^{m-3}N(z)^{2^j}+N(z)^{2^{m-2}}+N(z)^{2^{m-1}},
\end{align*}
so that $F_l+F_1=\beta\Tr_1^m(N(z))$. They prove that $F_l$ is EA-equivalent to the Li--Zhou--Li--Qu function $\bigl(x^3+xy^2+y^3+xy,\ x^5+x^4y+y^5+xy+x^2y^2\bigr)$~\cite{LZLQ}, and that $F_1$ is APN and new~\cite[Theorems 4, 5]{HIK}.

\begin{proposition}\label{prop:HIKbiv}
Let $m$ be odd. Up to EA-equivalence,
\[
 F_1\sim\bigl(x^3+xy^2+y^3+xy+\Tr(xy),\ x^5+x^4y+y^5+xy+x^2y^2\bigr).
\]
That is, $F_1$ is the Li--Zhou--Li--Qu function plus $(\Tr(xy),0)$.
\end{proposition}
\begin{proof}
Write $z=x+\beta y$ with $x,y\in K$, and identify the output $u+\beta v$ with $(u,u+v)$. Since $m$ is odd, $\bar\beta=\beta^2$. Since $i=m-2$ is odd, $\beta^{2^i}=\beta^2$. Expanding, with $q_r(x,y)=x^{2^r+1}+xy^{2^r}+y^{2^r+1}$, gives
\[
 z^3+\beta^2\bar z^3=\beta\,q_1(x,y),\qquad \beta z^{2^i+1}+\bar z^{2^i+1}=\beta^2q_{m-2}(x,y).
\]
So $G_1$ becomes $(q_{m-2},q_1)$. Moreover $N(z)=x^2+xy+y^2\equiv xy$ modulo linear terms, so $N(z)^{2^j}\equiv(xy)^{2^j}$.

The perturbation of $F_1$ has $u$-part $(xy)^{2^{m-2}}+(xy)^{2^{m-1}}$ and $v$-part $\sum_{j=1}^{m-3}(xy)^{2^j}$. After the output map, the second coordinate receives $\sum_{j=1}^{m-1}(xy)^{2^j}=xy+\Tr(xy)$.

Raise the first coordinate to the fourth power, a linear bijection. This turns $q_{m-2}$ into $x^5+x^4y+y^5$ and $(xy)^{2^{m-2}}+(xy)^{2^{m-1}}$ into $xy+x^2y^2$. Swapping the two coordinates gives the claim.

The same computation applied to $F_l$ gives the Li--Zhou--Li--Qu function, in accordance with~\cite[Theorem 4]{HIK}.
\end{proof}

For $m=5$, the ortho-derivative differential spectra of the bivariate functions in Proposition~\ref{prop:HIKbiv} coincide with those listed in~\cite[Table IV]{HIK} for $F_l$ and $F_1$.

Proposition~\ref{prop:HIKbiv} was obtained independently by Ichanska and Kaleyski~\cite[Theorem 6 and Eq.~(17)]{IK}. In their notation, the bivariate function of Proposition~\ref{prop:HIKbiv} is $\IFp_0=\IF_0+(\Tr(xy),0)$, where $\IF_0$ is the Li--Zhou--Li--Qu function, and it is linearly equivalent to the extended $(2,m-1)$-biprojective function
\[
 \IF_1(x,y)=\bigl(x^5+xy^4+y^5+t_2(xy),\ x^{2^{m-1}+1}+xy^{2^{m-1}}+y^{2^{m-1}+1}+t_{m-1}(xy)\bigr),\qquad t_r(z)=\sum_{j=0}^{r-1}z^{2^j}.
\]
They prove that $\IF_1$ is APN for every $m$ with $3\nmid m$~\cite[Theorem 5]{IK}, using a factorisation of $x^3+x^2+1$ over $\F_8$, and they show through ortho-derivative spectra that for $m\in\{4,8,10\}$ it is CCZ-inequivalent to all known families~\cite[Propositions 5, 8, 9]{IK}.

The family of~\cite[Theorem~4]{CLV} is the $\alpha$-extension of the Li--Zhou--Li--Qu family. It is $F^{\mathrm{CLV}}_\alpha=(f^{\mathrm{CLV}}_\alpha,g^{\mathrm{CLV}}_\alpha)$, with
\[
 f^{\mathrm{CLV}}_\alpha=x^3+xy+xy^2+\alpha y^3,\qquad g^{\mathrm{CLV}}_\alpha=x^5+xy+\alpha x^2y^2+\alpha x^4y+(1+\alpha)^2xy^4+\alpha y^5,
\]
and it is APN for every $m$ whenever $x^3+x+\alpha$ has no root in $K$. We searched for switching neighbours of the form $F^{\mathrm{CLV}}_\alpha+(\gamma_1,\gamma_2)\Tr(\delta xy)$. For $m=5$ and every admissible $\alpha$, the search over all $\delta\in K^*$ and $(\gamma_1,\gamma_2)\in K^2\setminus\{0\}$ gives exactly one APN function, with $\delta=\alpha$ and $(\gamma_1,\gamma_2)=(\alpha^{-1},0)$.

We now prove Theorem~\ref{thmD}. Write $f_\alpha=(1,0,1,\alpha)_2=x^3+xy^2+\alpha y^3$ and $h_\alpha=(1,\alpha,(1+\alpha)^2,\alpha)_4$. Then
\[
 F^{\mathrm{sw}}_\alpha=\bigl(f_\alpha+R_1(xy),\ h_\alpha+R_2(xy)\bigr),\qquad R_1(z)=z+\alpha^{-1}\Tr(\alpha z),\quad R_2(z)=z+\alpha z^2,
\]
and $F^{\mathrm{CLV}}_\alpha$ is the same function with $R_1(z)=z$. Let $M_\alpha=\left(\begin{smallmatrix}0&\alpha\\1&1\end{smallmatrix}\right)$. Then $f_\alpha(X)=\det(X,M_\alpha X^{(2)})$ and
\[
 M_\alpha M_\alpha^{(2)}=\begin{pmatrix}0&\alpha\\1&1\end{pmatrix}\begin{pmatrix}0&\alpha^2\\1&1\end{pmatrix}=\begin{pmatrix}\alpha&\alpha\\1&(1+\alpha)^2\end{pmatrix},
\]
so $h_\alpha(X)=\det\bigl(X,M_\alpha M_\alpha^{(2)}X^{(4)}\bigr)$.

\begin{lemma}\label{lem:invline2}
Let $S=\left(\begin{smallmatrix}s_1&s_2\\s_3&s_4\end{smallmatrix}\right)\in\GL(2,K)$ and $\Phi_S(v)=Sv^{(2)}$. Then $\Phi_S$ preserves a $K$-line if and only if $s_3=0$ or $s_3x^3+s_1x^2+s_4x+s_2$ has a root in $K$. If $S=P^{-1}M_\alpha P^{(2)}$ with $P\in\GL(2,K)$ and $\alpha$ admissible for $q=2$, then $\Phi_S$ preserves no $K$-line.
\end{lemma}
\begin{proof}
The map $\Phi_S$ is semilinear: $\Phi_S(cv)=c^2\Phi_S(v)$ for $c\in K$. Hence $\Phi_S(Kv)=K\Phi_S(v)$, and the line $Kv$ is preserved if and only if $\Phi_S(v)\in Kv$. Every $K$-line is either $K\binom10$ or $K\binom x1$ for a unique $x\in K$.
\begin{itemize}
\item $\Phi_S\binom10=\binom{s_1}{s_3}$ lies in $K\binom10$ if and only if $s_3=0$.
\item $\Phi_S\binom x1=S\binom{x^2}{1}=\binom{s_1x^2+s_2}{s_3x^2+s_4}$ lies in $K\binom x1$ if and only if $s_1x^2+s_2=x(s_3x^2+s_4)$, that is, $s_3x^3+s_1x^2+s_4x+s_2=0$.
\end{itemize}
This proves the first claim. For the second, let $S=P^{-1}M_\alpha P^{(2)}$. Since $(Pv)^{(2)}=P^{(2)}v^{(2)}$,
\[
 P\,\Phi_S(v)=M_\alpha P^{(2)}v^{(2)}=M_\alpha(Pv)^{(2)}=\Phi_{M_\alpha}(Pv),
\]
so $P\circ\Phi_S=\Phi_{M_\alpha}\circ P$. The $K$-linear bijection $P$ maps lines to lines, so $Kv$ is $\Phi_S$-stable if and only if $K\,Pv$ is $\Phi_{M_\alpha}$-stable. For $M_\alpha$ we have $s_3=1\ne0$ and the cubic is $x^3+x+\alpha=\phi_{2,\alpha}(x)$, which has no root since $\alpha$ is admissible. So $\Phi_{M_\alpha}$, and hence $\Phi_S$, preserves no line.
\end{proof}

In the proof of Theorem~\ref{thmD}, Lemma~\ref{lem:invline2} is used as follows: in each case, a putative zero of $D_AF^{\mathrm{sw}}_\alpha$ forces the entries of $S$ to satisfy one of the two conditions of the first part, which contradicts the second part.

\begin{proof}[Proof of Theorem~\ref{thmD}]
Let $A\ne0$, $X\in K^2$, $P=(A\;X)$ and $T=\det P$. Since $R_1(z)=z+\alpha^{-1}\Tr(\alpha z)$ and $F^{\mathrm{CLV}}_\alpha$ is APN~\cite[Theorem~4]{CLV}, we have
\[
 D_AF^{\mathrm{sw}}_\alpha(X)=D_AF^{\mathrm{CLV}}_\alpha(X)+\bigl(\alpha^{-1}\Tr(\alpha T),0\bigr)
\]
by Lemma~\ref{lem:deriv}(ii). Hence a nontrivial zero of $D_AF^{\mathrm{sw}}_\alpha$ must satisfy $\Tr(\alpha T)=1$, so in particular $T\ne0$.

Put $S=P^{-1}M_\alpha P^{(2)}$, $t=\tr S$ and $d=\det S=\alpha T$. Then $P^{-1}M_\alpha M_\alpha^{(2)}P^{(4)}=SS^{(2)}$. By Lemma~\ref{lem:deriv}(i), $D_AF^{\mathrm{sw}}_\alpha(X)=0$ means
\[
 t=\frac{R_1(T)}{T}=1+\frac{1}{d},\qquad \tr\bigl(SS^{(2)}\bigr)=\frac{R_2(T)}{T}=1+d,\qquad \Tr(d)=1 .
\]
Write $p=s_1s_4$, $e=s_2s_3$ and $w=s_2+s_3$, so that $d=p+e$. Since $\tr(SS^{(2)})=s_1^3+s_4^3+s_2s_3(s_2+s_3)=t^3+tp+ew$, the second equation becomes $t^3+td+te+ew=1+d$. Using $td=d+1$ from the first equation, we get
\begin{equation}\label{eq:key}
 e\,(w+t)=t^3 .
\end{equation}
By Lemma~\ref{lem:invline2}, $\Phi_S$ preserves no $K$-line. We derive a contradiction in each case.

\emph{Case $t=0$, i.e.\ $d=1$.} Then $s_4=s_1$, and~\eqref{eq:key} gives $e=0$ or $w=0$.
\begin{itemize}
\item If $e=0$, then $s_1^2=d=1$, and $s_3=0$ or $s_2=0$. If $s_3=0$, then $\Phi_S$ preserves $K\binom10$ by Lemma~\ref{lem:invline2}; if $s_2=0$, then $\Phi_S\binom01=\binom01$. Both are contradictions.
\item If $w=0$, then $s_2=s_3=1+s_1$, and $\Phi_S\binom11=\binom11$, a contradiction.
\end{itemize}

\emph{Case $t\ne0$.} By~\eqref{eq:key}, $e\ne0$, and $w=t+t^3/e$. Put $u=e/t^2$. We use that, for $\gamma\ne0$, $X^2+\gamma X+\delta$ has a root in $K$ if and only if $\Tr(\delta/\gamma^2)=0$. We also use the identity
\begin{equation}\label{eq:trid}
 \Tr\Bigl(\frac{z^3}{(z+1)^2}\Bigr)=\Tr(z)\qquad(z\ne1),
\end{equation}
which follows from $\frac{z^3}{(z+1)^2}=v+1+\frac1v+\frac1{v^2}$ with $v=z+1$.

\begin{itemize}
\item \emph{Subcase $w\ne0$, i.e.\ $u\ne1$.} The roots $s_2,s_3$ of $X^2+wX+e$ lie in $K$, so $0=\Tr(e/w^2)=\Tr\bigl(u^3/(u+1)^2\bigr)=\Tr(u)$. The roots $s_1,s_4$ of $X^2+tX+p$ lie in $K$, so
\[
 0=\Tr(p/t^2)=\Tr(u)+\Tr(d/t^2)=\Tr(u)+\Tr\bigl(d^3/(d+1)^2\bigr)=\Tr(u)+\Tr(d),
\]
using $t=(d+1)/d$ and~\eqref{eq:trid}. Hence $\Tr(d)=0$, a contradiction.

\item \emph{Subcase $w=0$.} Then $e=t^2$, so $s_2=s_3=t\ne0$ and $p=d+t^2$. Put $E=t^3+s_1t(1+s_4)+(1+s_4)^2$. Using $s_1=t+s_4$ and $s_4^2+ts_4=p=d+t^2$,
\[
 E=t^3+t^2+t(s_4^2+ts_4)+(s_4^2+ts_4)+1=t^3+t^2+t(d+t^2)+d+t^2+1=td+d+1=0 .
\]
If $s_4=1$, this gives $E=t^3=0$, which is impossible. So $x_0=t/(1+s_4)\in K$ is defined, and
\[
 s_3x_0^3+s_1x_0^2+s_4x_0+s_2=\frac{t}{(1+s_4)^3}\,E=0 .
\]
By Lemma~\ref{lem:invline2}, $\Phi_S$ preserves the line $K\binom{x_0}{1}$, a contradiction.
\end{itemize}

Hence $D_AF^{\mathrm{sw}}_\alpha$ has only the zeros $X\in\{0,A\}$, and $F^{\mathrm{sw}}_\alpha$ is APN.
\end{proof}

\begin{remark}\label{rem:sw}\leavevmode
\begin{enumerate}[label=(\alph*)]
\item The proof uses neither $3\nmid m$ nor the parity of $m$. For $\alpha=1$ it gives a proof of~\cite[Theorem 5]{IK}, and hence for $m$ odd of~\cite[Theorem 5]{HIK}, different from the ones given there. We also checked Theorem~\ref{thmD} by computer. For every $\alpha$ when $2\le m\le9$, and for a sample of $\alpha$ when $m\in\{10,11\}$, $F^{\mathrm{sw}}_\alpha$ is APN \emph{exactly} for the admissible $\alpha$.
\item \emph{Even $m$.} The argument of~\cite{HIK} needs $m$ odd in several places:
\begin{itemize}
\item the BHK base family is defined only for $m$ odd~\cite[Theorem 2]{HIK};
\item $(1,\beta)$ is a basis of $\F_{2^{2m}}$ over $\F_{2^m}$ only when $\F_4\not\subseteq\F_{2^m}$;
\item the identities $\bar\beta=\beta^2$ and $\beta^{2^{m-2}}=\beta^2$ hold only for $m$ odd;
\item \cite[Lemma 3]{HIK} uses that cubing is a bijection of $\F_{2^m}$.
\end{itemize}
The bivariate setting avoids all of these. The base family~\cite[Theorem~4]{CLV} is APN for every $m$, Lemma~\ref{lem:invline2} holds for every $m$, and the trace step only uses the solvability criterion for quadratics and~\eqref{eq:trid}. When $m$ is even, the case $t=0$ (i.e.\ $d=1$) cannot occur, because $\Tr(1)=0$.

Consequently, for $m$ even with $3\nmid m$, the function
\[
 \bigl(x^3+xy^2+y^3+xy+\Tr(xy),\ x^5+x^4y+y^5+xy+x^2y^2\bigr),
\]
which is the switching neighbour of the Li--Zhou--Li--Qu function~\cite{LZLQ}, is APN. This was also proved in~\cite[Theorem 5]{IK}, where it is shown that it gives new CCZ-classes for $m\in\{4,8,10\}$. Theorem~\ref{thmD} extends this to all admissible $\alpha$, and in particular to even $m$ with $3\mid m$, which is covered neither by~\cite{HIK} nor by~\cite{IK}.
\item The same reduction applies to $F^{\mathrm{CLV}}_\alpha$ itself: there the conditions become $t=1$ and $\tr(SS^{(2)})=1+d$, and the CLV theorem asserts that they have no solution in the twisted class of $M_\alpha$. Theorem~\ref{thmD} only needs the extra case $\Tr(d)=1$, where the trace identity~\eqref{eq:trid} makes the argument elementary.
\item For $m=5$, the ortho-derivative spectra of $F^{\mathrm{sw}}_\alpha$ for all $\alpha$ tested coincide with that of $\alpha=1$. The same holds for $m=4$ (all five admissible $\alpha$) and for $m=8$ ($\alpha\in\{1,2,4\}$, field $\F_2[x]/(x^8+x^4+x^3+x^2+1)$); for $m=4$ the spectrum is $\{0^{38256},2^{22116},4^{4230},6^{648},8^{30}\}$, that of $\IF_1$ in~\cite[Table 5]{IK}. For $m=9$ the family gives a new CCZ-class (Section~\ref{sec:comp}).
\item \emph{The case $m=6$.} Here $3\mid m$, and none of the functions $\IG_s,\IGp_s$ of~\cite{IK} (with $s\le\frac{m-1}2$, in particular $\IG_1=\IF_0$ and $\IGp_1=\IF_1$) is APN~\cite[Sec.~8]{IK}. All $21$ admissible $\alpha\in\F_{2^6}=\F_2[x]/(x^6+x+1)$ give the same ortho-derivative spectrum for $F^{\mathrm{sw}}_\alpha$, namely
\[\{0^{10173780},2^{5090166},4^{1265283},6^{213372},8^{27441},10^{2727},12^{234},14^{63},16^{18},18^{36}\},\]
and the same spectrum for $F^{\mathrm{CLV}}_\alpha$, namely
\[\{0^{10172943},2^{5089491},4^{1269000},6^{211509},8^{26829},10^{3006},12^{288},16^{18},18^{36}\}.\]
Hence $F^{\mathrm{sw}}_\alpha$ and $F^{\mathrm{CLV}}_\alpha$ are CCZ-inequivalent for $m=6$. A comparison with the other known APN functions on $\F_2^{12}$ is left open.
\item \emph{Extended biprojective form.} In the terminology of~\cite{IK}, $F^{\mathrm{CLV}}_\alpha$ (family F25 of~\cite[Table 3]{IK}) is an extended $(1,2)$-biprojective function with trace parameter $\varepsilon=\alpha$, since $xy+\alpha x^2y^2=\alpha^{-1}t_2(\alpha xy)$~\cite[Sec.~7.1]{IK}. By definition, $F^{\mathrm{sw}}_\alpha=F^{\mathrm{CLV}}_\alpha+(\alpha^{-1}\Tr(\alpha xy),0)$ is the switching neighbour of $F^{\mathrm{CLV}}_\alpha$ in the direction $(\alpha^{-1},0)$ by the Boolean function $\Tr(\alpha xy)$. For $\alpha=1$ this is the relation $\IFp_0=\IF_0+(\Tr(xy),0)$ of~\cite[Eq.~(17)]{IK}, so Theorem~\ref{thmD} is the $\alpha$-analogue of the switching relation between $\IG_1=\IF_0$ and $\IGp_1=\IF_1$~\cite[Proposition 3]{IK}.
\end{enumerate}
\end{remark}

\section{The Shi--Qu--Li families: proof of Theorem~\ref{thmE}}\label{sec:sql}

\subsection{Set-up}
We now apply the matrix method of Section~\ref{sec:HIK} to the families built on the second BHK quadrinomial. Here the exponent $2$ is replaced by $\sigma=2^{(m-1)/2}$, and the relation $M_\alpha M_\alpha^{(2)}$ of Section~\ref{sec:HIK} is replaced by a telescoping identity.
Let $m$ be odd, $s=\frac{m-1}{2}$ and $\sigma=2^s$. Since $\gcd(s,m)=1$, $\sigma$ generates $\mathrm{Gal}(K/\F_2)$. Since $2s=m-1$, the map $\sigma^2$ acts on $K$ as $z\mapsto z^{1/2}$. In particular $\sqrt\alpha=\alpha^{\sigma^2}$, and $2\sigma^2$ acts as the identity on $K$.

Write $q_r(x,y)=x^{2^r+1}+xy^{2^r}+y^{2^r+1}$. Shi, Qu and Li show that their functions $F_3,F_2$ are EA-equivalent to
\[
 \cG_e(x,y)=\bigl(q_s(x,y)+t_s(xy)+e\Tr(xy),\ q_1(x,y)+xy+\Tr(xy)\bigr),\qquad e\in\{0,1\},
\]
and prove that these are APN for $m\ge5$ odd with $3\nmid m$~\cite[Lemma 3 and Theorem 1]{SQL}. Since $\sigma^{-2}$ acts as squaring on $K$, the quadratic part is $(q_s,q_1)=[(1,0,1,1)_\sigma,(1,0,1,1)_{\sigma^{-2}}]$. This is $\cF_1$ with $q=\sigma$, in the form of~\cite[Remark III.3]{Gologlu}.

With
\[
 M_\alpha=\begin{pmatrix}0&\alpha\\1&1\end{pmatrix},\qquad M'=\adj\bigl(M_{\alpha^2}M_{\alpha^{2\sigma}}\bigr)=\begin{pmatrix}1+\alpha^{2\sigma}&\alpha^2\\1&\alpha^2\end{pmatrix},
\]
we have $\varphi_{M_\alpha,s}=(1,0,1,\alpha)_\sigma$ and $\varphi_{M',1}=(1,(1+\alpha)^{2\sigma},\alpha^2,\alpha^2)_2$. Hence
\[
 \cG_{e,\alpha}(X)=\bigl(\varphi_{M_\alpha,s}(X)+\sqrt\alpha\,R_1(xy),\ \varphi_{M',1}(X)+\alpha^{\sigma+1}R_2(xy)\bigr),
\]
where $R_1(z)=t_s(z)+e\Tr(z)$ and $R_2(z)=z+\Tr(z)$ are $\F_2$-linear. For $\alpha=1$, $M_1=M'=M:=\left(\begin{smallmatrix}0&1\\1&1\end{smallmatrix}\right)$ and $\cG_{e,1}=\cG_e$.

Note that $\varphi_{M',1}$ is the right part $(1,\alpha,(1+\alpha)^\sigma,\alpha)_{\sigma^2}$ of the CLV extension of $\cF_1$, raised to the power $\sigma^{-2}=2$. The coefficients $\sqrt\alpha$ and $\alpha^{\sigma+1}$ arise as follows. Transport $\cG_e$ along a matrix $M$ with $\det M=1$ and $f_1\circ M=af_\alpha$. Then $xy\circ M=xy+(\text{linear})$, and~\eqref{eq:det} gives $a^{-1}=\sqrt\alpha$ and $b'^{-1}=\alpha^{\sigma+1}$ for the two output scalings.

\subsection{Relation with extended biprojective functions}
The functions $\cG_e$ coincide with two members of the switching series of Ichanska and Kaleyski~\cite[Sec.~4.5]{IK}. With $t_r(z)=\sum_{j=0}^{r-1}z^{2^j}$, they define, for $s\ge1$,
\begin{align*}
 \IG_s(x,y)&=\bigl(q_s(x,y)+t_s(xy),\ x^{2^{2s}+1}+x^{2^{2s}}y+y^{2^{2s}+1}+t_{2s}(xy)\bigr),\\
 \IGp_s(x,y)&=\bigl(q_{2s}(x,y)+t_{2s}(xy),\ q_{m-s}(x,y)+t_{m-s}(xy)\bigr).
\end{align*}

\begin{proposition}\label{prop:IKid}
Let $m$ be odd and $s=\frac{m-1}{2}$. Let $\tau(x,y)=(y,x)$, $\Lambda_0(u,v)=(u,v^2)$ and $\Lambda_1(u,v)=(v^{2^s},u^2)$. Then
\[
 \cG_0=\Lambda_0\circ\IG_s,\qquad \cG_1=\Lambda_1\circ\IGp_s\circ\tau .
\]
In particular, $\cG_0$ and $\cG_1$ are linearly equivalent to $\IG_s$ and $\IGp_s$, respectively.
\end{proposition}
\begin{proof}
Write $\IG_s=(f_s,g_s)$. The first coordinates of $\cG_0$ and $\IG_s$ agree. Since $2^{2s+1}=2^m$, squaring gives $\bigl(x^{2^{2s}+1}+x^{2^{2s}}y+y^{2^{2s}+1}\bigr)^2=x^3+xy^2+y^3=q_1(x,y)$ and $t_{2s}(z)^2=\sum_{j=1}^{m-1}z^{2^j}=z+\Tr(z)$, so $g_s^2=q_1+xy+\Tr(xy)$. This proves the first identity.
By~\cite[Proposition 3]{IK}, $\IGp_s=\bigl(g_s\circ\tau,\ (f_s\circ\tau)^{2^{m-s}}+\Tr(xy)\bigr)$. Since $xy$ is symmetric, $\IGp_s\circ\tau=\bigl(g_s,(f_s+\Tr(xy))^{2^{m-s}}\bigr)$, and applying $\Lambda_1$ gives $\bigl(f_s+\Tr(xy),g_s^2\bigr)=\cG_1$.
\end{proof}

\begin{corollary}\label{cor:IKconj}
Let $m\ge5$ be odd with $3\nmid m$ and $s=\frac{m-1}2$. Then $\IG_s$ and $\IGp_s$ are APN, and they are EA-equivalent to the functions $F_3$ and $F_2$ of~\cite{HIK}, respectively. That is, parts (a) and (c) of~\cite[Conjecture 2]{IK} hold for $s=\frac{m-1}2$.
\end{corollary}
\begin{proof}
By~\cite[Lemma 3 and Theorem 1]{SQL}, $F_3$ and $F_2$ are EA-equivalent to $\cG_0$ and $\cG_1$, respectively, and these are APN. Apply Proposition~\ref{prop:IKid}.
\end{proof}

Consequently, the functions $\cG_{0,\alpha}$ and $\cG_{1,\alpha}$ of Theorem~\ref{thmE} are $\alpha$-extensions of $\IG_{(m-1)/2}$ and $\IGp_{(m-1)/2}$, and for $3\mid m$ they provide APN functions in their place: for $m=9$, $\IG_4$ and $\IGp_4$ are not APN~\cite[Sec.~8]{IK}, in accordance with Remark~\ref{rem:sqlalpha}(b) below, since $\alpha=1$ is not admissible.

\subsection{The twisted norm}

\begin{lemma}\label{lem:twnorm}
Let $\Phi(v)=M_\alpha v^{(\sigma)}$ on $K^2$ and $\cN=M_\alpha M_\alpha^{(\sigma)}\cdots M_\alpha^{(\sigma^{m-1})}$.
\begin{enumerate}[label=(\roman*)]
\item $\Phi^m=\cN$, $\cN^{(\sigma)}=M_\alpha^{-1}\cN M_\alpha$, and $\Phi\circ\cN=\cN\circ\Phi$.
\item $\Phi$ preserves a $K$-line if and only if $x^{\sigma+1}+x+\alpha$ has a root in $K$.
\item The characteristic polynomial of $\cN$ is $X^2+X+1$ if $\alpha$ is admissible for $\sigma$, and $(X+1)^2$ otherwise.
\end{enumerate}
\end{lemma}
\begin{proof}
(i) Write $M=M_\alpha$; it is invertible since $\det M=\alpha\ne0$ ($\alpha=0$ is not admissible, as $x=0$ is a root). Since $(Yv)^{(\sigma)}=Y^{(\sigma)}v^{(\sigma)}$, induction on $k$ gives
\[
 \Phi^k(v)=M\,M^{(\sigma)}\cdots M^{(\sigma^{k-1})}\,v^{(\sigma^k)}\qquad(k\ge1).
\]
For $k=m$ we have $v^{(\sigma^m)}=v$, because $\sigma^m=\mathrm{id}$ on $K$; hence $\Phi^m=\cN$. Next, using $M^{(\sigma^m)}=M$,
\[
 \cN^{(\sigma)}=M^{(\sigma)}M^{(\sigma^2)}\cdots M^{(\sigma^{m-1})}M=M^{-1}\bigl(M\,M^{(\sigma)}\cdots M^{(\sigma^{m-1})}\bigr)M=M^{-1}\cN M.
\]
Finally, $\Phi(\cN v)=M\cN^{(\sigma)}v^{(\sigma)}=MM^{-1}\cN Mv^{(\sigma)}=\cN\Phi(v)$. (Equivalently, $\Phi\circ\Phi^m=\Phi^m\circ\Phi$.)

(ii) The line $K\binom10$ is mapped to $K\binom01$. Also $\Phi\binom x1=\binom{\alpha}{x^\sigma+1}$, which lies in $K\binom x1$ if and only if $x^{\sigma+1}+x+\alpha=0$.

(iii) By (i), the characteristic polynomial $\chi$ of $\cN$ is $\sigma$-invariant, so $\chi\in\F_2[X]$. Moreover $\det\cN=\prod_{i=0}^{m-1}\alpha^{\sigma^i}=N_{K/\F_2}(\alpha)=\alpha^{2^m-1}=1$, since $\alpha\ne0$, so $\chi\in\{X^2+X+1,(X+1)^2\}$.

Suppose $\chi=X^2+X+1$. Its roots are the elements of $\F_4\setminus\F_2$, and $\F_4\not\subseteq K$ since $m$ is odd, so $\chi$ has no root in $K$. A line $Kv$ is $\cN$-invariant if and only if $v$ is an eigenvector of the $K$-linear map $\cN$ with an eigenvalue in $K$, which would be a root of $\chi$. Hence $\cN$ preserves no line. On the other hand, $\Phi$ is $\sigma$-semilinear, so $\Phi(Kv)=K\Phi(v)$; if $\Phi(Kv)=Kv$, then $\cN(Kv)=\Phi^m(Kv)=Kv$ by (i). So $\Phi$ preserves no line either, and $\alpha$ is admissible by (ii).

If $\chi=(X+1)^2$, then $\det(\cN+I)=\chi(1)=0$, so $W=\ker(\cN+I)=\{w:\cN w=w\}$ is a nonzero $K$-subspace. It is $\Phi$-stable: if $\cN w=w$, then $\cN\Phi(w)=\Phi(\cN w)=\Phi(w)$ by (i). If $\dim W=1$, then $W$ is a $\Phi$-stable line. If $W=K^2$, then $\Phi^m=\mathrm{id}$. By Speiser's lemma (Hilbert's Theorem~90 for $\GL_2$), $K^2$ is spanned by $\Phi$-fixed vectors, so some line is $\Phi$-stable. In both cases $\alpha$ is not admissible.
\end{proof}

For $\alpha=1$ we get $\cN=M^m$, and Lemma~\ref{lem:twnorm} becomes the dichotomy $3\nmid m$ versus $3\mid m$ underlying~\cite{SQL}.

\subsection{Telescoping}
For $P\in\GL(2,K)$ put $S=P^{-1}M_\alpha P^{(\sigma)}$ and $U=P^{-1}M'P^{(2)}$. Since $2\sigma^2=\mathrm{id}$ and $M'^{(\sigma^2)}=\adj(M_\alpha M_{\alpha^\sigma})$,
\begin{equation}\label{eq:tele}
 S\,S^{(\sigma)}\,U^{(\sigma^2)}=P^{-1}M_\alpha M_{\alpha^\sigma}\adj(M_\alpha M_{\alpha^\sigma})P=\alpha^{\sigma+1}I,
\end{equation}
and
\begin{equation}\label{eq:normS}
 \cN_\sigma(S):=S\,S^{(\sigma)}\cdots S^{(\sigma^{m-1})}=P^{-1}\cN P .
\end{equation}

\begin{proposition}\label{prop:alphafree}
Let $T\ne0$, $b=t_s(T)$, $\delta=\Tr(T)$, and $S_0=\alpha^{-\sigma^2}P^{-1}M_\alpha P^{(\sigma)}$. Then $D_A\cG_{e,\alpha}(X)=0$ if and only if
\[
 \text{(a)}\ \tr S_0=h:=\frac{b+e\delta}{T},\qquad
 \text{(b)}\ \det S_0=d:=\frac{T^\sigma}{T},\qquad
 \text{(c)}\ \tr\bigl(S_0S_0^{(\sigma)}\bigr)=\frac{T^{\sigma^2}+\delta}{T}.
\]
Moreover, if $\alpha$ is admissible for $\sigma$, then
\[
 \text{(d)}\ \cN_\sigma(S_0)\ \text{has the irreducible characteristic polynomial}\ X^2+X+1 .
\]
\end{proposition}
\begin{proof}
Let $S=\alpha^{\sigma^2}S_0$. By Lemma~\ref{lem:deriv}, $D_A\cG_{e,\alpha}(X)=0$ if and only if
\[
 \tr S=\sqrt\alpha\,R_1(T)/T\quad\text{and}\quad\tr U=\alpha^{\sigma+1}(T+\delta)/T .
\]
The first equation is (a). For (b), note that $\det S=\alpha T^{\sigma-1}$ and $\alpha^{2\sigma^2}=\alpha$.

For (c), raise the second equation to the power $\sigma^2$ and use~\eqref{eq:tele} together with $\tr(V^{-1})=\tr V/\det V$:
\[
 \alpha^{\sigma+1}\frac{\tr(SS^{(\sigma)})}{\det(SS^{(\sigma)})}=\alpha^{(\sigma+1)\sigma^2}\Bigl(1+\frac{\delta}{T^{\sigma^2}}\Bigr).
\]
Since $SS^{(\sigma)}=\alpha^{\sigma^2+\sigma^3}S_0S_0^{(\sigma)}$, $\det(S_0S_0^{(\sigma)})=T^{\sigma^2-1}$, $\alpha^{2\sigma^2}=\alpha$ and $\alpha^{2\sigma^3}=\alpha^\sigma$, all powers of $\alpha$ cancel and we obtain (c). All steps are reversible.

Finally, $\cN_\sigma(S_0)=N_{K/\F_2}(\alpha)^{-1}\cN_\sigma(S)=P^{-1}\cN P$, so (d) follows from Lemma~\ref{lem:twnorm}(iii).
\end{proof}

Conditions (a)--(d) do not involve $\alpha$. For $\alpha=1$ and $3\nmid m$ they are exactly the relations~\cite[(14), (16), (18), (21)]{SQL}. Relation (c) is their (18), which they derive from (15) and (17).

\subsection{Proof of Theorem~\ref{thmE}}
Let $A\ne0$ and $D_A\cG_{e,\alpha}(X)=0$.

If $T=0$, then $X=\mu A$ with $\mu\in K$, and the perturbation contributes $R_i(0)=0$ by Lemma~\ref{lem:deriv}(ii). The first coordinate gives
\[
 0=\bigl((1+\mu)^{\sigma+1}+\mu^{\sigma+1}+1\bigr)f_\alpha(A)=(\mu^\sigma+\mu)f_\alpha(A).
\]
Here $f_\alpha(A)\ne0$ because $\alpha$ is admissible, so $\mu\in\F_2$ and $X\in\{0,A\}$. Unlike in~\cite{SQL}, this case does not need $K\cap\F_8=\F_2$.

If $T\ne0$, Proposition~\ref{prop:alphafree} yields $S_0\in\GL(2,K)$ satisfying (a)--(d). By Proposition~\ref{prop:B} in Appendix~\ref{app:thmE}, no such matrix exists. Hence $\cG_{e,\alpha}$ is APN. The proof in Appendix~\ref{app:thmE} is self-contained. It follows the strategy of~\cite[Lemma~4]{SQL}, where the case $\alpha=1$ is treated: the matrices $P$ and $M_\alpha$ enter only through (a)--(d), and the contradiction always comes from (d). \qed

\begin{remark}\label{rem:sqlalpha}\leavevmode
\begin{enumerate}[label=(\alph*)]
\item The case $m=3$ is not covered by~\cite{SQL}, but it is covered by Theorem~\ref{thmE}. Accordingly, a computer check confirms that $\cG_{e,\alpha}$ is APN for all three admissible $\alpha$ and both values of $e$.
\item For $m\in\{5,7,9\}$, $\cG_{e,\alpha}$ is APN \emph{exactly} for the admissible $\alpha$ (computer check over all $\alpha\in K^*$), in accordance with Lemma~\ref{lem:twnorm}(iii). 
\item For $3\nmid m$, the ortho-derivative spectra of $\cG_{e,\alpha}$ and $\cG_{e,1}$ coincide for all $\alpha$ tested ($m=5,7$). This agrees with the transport construction above, which indicates that for $3\nmid m$ the function $\cG_{e,\alpha}$ is obtained from $\cG_e$ by an EA-transformation. We expect that new functions arise only when $3\mid m$; a proof would need to control the linear terms produced by the transport.
\item Starting from the second BHK function $G_2$ ($i=(m-2)^{-1}$ mod $n$), as in Section~\ref{sec:HIK}, we enumerated all perturbations $\sum_jc_jN(z)^{2^j}$ with $c_j\in\F_4$ for $m=5,7$. Apart from $G_2$, $F_2$ and $F_3$, exactly one further APN function appears: $G_2+N+\beta N^2+\beta^2N^{2^s}$, $s=\frac{m-1}2$. Its bivariate form is $(q_s+xy+(xy)^\sigma,\ q_1+xy+(xy)^2)$. Its ortho-derivative spectra coincide with those of Carlet's functions $[xy,(1,1,0,d)_{\sigma}]$ for $m=5,7,9$, including the $\alpha$-extension for $m=9$. So it does not appear to give new functions.
\end{enumerate}
\end{remark}

\section{Computations for $n=18$}\label{sec:comp}

We use the ortho-derivative differential spectrum $\mathcal D(F)$ recalled in Section~\ref{sec:prel} to distinguish CCZ-classes.

\subsection{Known APN families on $\F_2^{18}$}
To claim that our functions are new for $n=18$, we compare them with every known infinite family of APN functions that is defined in dimension $18$. We use the lists of~\cite[Tables 1--3]{IK}, which are the most recent ones and contain the refined list of~\cite{BCV}, together with the trivariate families of Li and Kaleyski~\cite{LK}. We refer to the families by their labels in~\cite[Tables 2 and 3]{IK}. Table~\ref{tab:fam} lists the families, with their conditions, and what we computed; the details follow. Two remarks on the scope of the comparison. First, it is relative to this list: families published after~\cite{IK}, as well as sporadic APN functions on $\F_2^{18}$, are not considered. Second, for some families the statement that the computed members represent all members of the family rests on published equivalence results rather than on our own arguments, namely~\cite[Thm.~5.1(d)]{GK} for F3, \cite[Thm.~2.4 and Thm.~3.6]{Kolsch} for F24, and~\cite[Theorem~2]{Yoshiara16} for the power functions.

{\scriptsize
\begin{longtable}{@{}l>{\raggedright\arraybackslash}p{4.5cm}>{\raggedright\arraybackslash}p{4.3cm}l>{\raggedright\arraybackslash}p{2.5cm}@{}}
\caption{Known infinite families of APN functions, as listed in~\cite[Tables 1--3]{IK} (with the same labels), together with the trivariate families of~\cite{LK}, and their status for $n=18$. In the bivariate families $n=2m$; for F13 and LK, $n=3m$. ``All'' means that the computed members represent every member of the family up to equivalence; $g=2$ is a primitive element of the field used.}\label{tab:fam}\\
\toprule
ID & Function & Conditions & Source & Status for $n=18$\\
\midrule
\endfirsthead
\toprule
ID & Function & Conditions & Source & Status for $n=18$\\
\midrule
\endhead
\bottomrule
\endfoot
\multicolumn{5}{@{}l}{\emph{Power functions} \cite[Table 1]{IK}}\\
Gold & $x^{2^i+1}$ & $\gcd(i,n)=1$ & \cite{Gold,Nyberg} & all: $i\in\{1,5,7\}$\\
Kasami & $x^{2^{2i}-2^i+1}$ & $\gcd(i,n)=1$ & \cite{JW,Kasami} & not quadratic for $i>1$; covered by~\cite{Yoshiara16}\\
Welch & $x^{2^t+3}$ & $n=2t+1$ & \cite{DobWelch} & not defined\\
Niho & $x^{2^t+2^{t/2}-1}$, $t$ even; $x^{2^t+2^{(3t+1)/2}-1}$, $t$ odd & $n=2t+1$ & \cite{DobNiho} & not defined\\
Inverse & $x^{2^{2t}-1}$ & $n=2t+1$ & \cite{BD,Nyberg} & not defined\\
Dobbertin & $x^{2^{4i}+2^{3i}+2^{2i}+2^i-1}$ & $n=5i$ & \cite{Dob5} & not defined\\
\midrule
\multicolumn{5}{@{}l}{\emph{Quadratic families in univariate form} \cite[Table 2]{IK}}\\
F1--F2 & $x^{2^s+1}+u^{2^k-1}x^{2^{ik}+2^{mk+s}}$ & $n=pk$, $\gcd(k,3)=\gcd(s,3k)=1$, $p\in\{3,4\}$, $i=sk\bmod p$, $m=p-i$, $n\ge12$, $u$ primitive & \cite{BCLbin} & not defined\\
F3 & $sx^{q+1}+x^{2^i+1}+x^{q(2^i+1)}+cx^{2^iq+1}+c^qx^{2^i+q}$ & $q=2^m$, $n=2m$, $\gcd(i,m)=1$, $c\in\F_{2^n}$, $s\in\F_{2^n}\setminus\F_q$, $X^{2^i+1}+cX^{2^i}+c^qX+1$ has no solution with $x^{q+1}=1$ & \cite{BC08} & all (via Carlet, $j\in\{1,2,4\}$)\\
F4 & $x^3+a^{-1}\Tr_1^n(a^3x^9)$ & $a\ne0$ & \cite{BCL09a} & all: $a\in\{1,g\}$\\
F5 & $x^3+a^{-1}\Tr_3^n(a^3x^9+a^6x^{18})$ & $3\mid n$, $a\ne0$ & \cite{BCL09b} & all: $a\in\{1,g\}$\\
F6 & $x^3+a^{-1}\Tr_3^n(a^6x^{18}+a^{12}x^{36})$ & $3\mid n$, $a\ne0$ & \cite{BCL09b} & all: $a\in\{1,g\}$\\
F7--F9 & $ux^{2^s+1}+u^{2^k}x^{2^{-k}+2^{k+s}}+vx^{2^{-k}+1}+wu^{2^k+1}x^{2^s+2^{k+s}}$ & $n=3k$, $\gcd(k,3)=\gcd(s,3k)=1$, $v,w\in\F_{2^k}$, $vw\ne1$, $3\mid(k+s)$, $u$ primitive & \cite{BBMM} & not defined\\
F10 & $a^2x^{2^{2m+1}+1}+b^2x^{2^{m+1}+1}+ax^{2^{2m}+2}+bx^{2^m+2}+(c^2+c)x^3$ & $n=3m$, $m$ odd, $L(x)=ax^{2^{2m}}+bx^{2^m}+cx$ satisfies~\cite[Lemma 8]{BCCCV} & \cite{BCCCV} & not defined\\
F11 & $x^3+a(x^{2^i+1})^{2^k}+bx^{3\cdot2^m}+c(x^{2^{i+m}+2^m})^{2^k}$ & $n=10$, or $n=2m$, $m$ odd, $3\nmid m$, with conditions on $(a,b,c)$ and $i$ & \cite{BHK} & not defined\\
F12 & $a\Tr_m^n(bx^{2^i+1})+a^q\Tr_m^n(cx^{2^s+1})$ & $n=2m$, $m$ odd, $q=2^m$, $a\notin\F_q$, $\gcd(i,n)=1$, $i,s,b,c$ as in~\cite[Thm.~2]{ZKLPT} & \cite{ZKLPT} & all: $919$ functions (all $i$, cases i)--vi)); case i) $\sim F_{\alpha,q}$ (Thm.~\ref{thm:ZKLPT})\\
F13 & $L(z)^{2^m+1}+vz^{2^m+1}$ & $n=3m$, $\gcd(s,m)=1$, $v\in\F_{2^m}^*$, $\mu\in\F_{2^{3m}}^*$, $L(z)=z^{2^{m+s}}+\mu z^{2^s}+z$ permutes $\F_{2^{3m}}$ & \cite{LZLQ} & all: $1548204$ members up to Frobenius, $s\in\{1,5,7,11,13,17\}$ (certificate $c\ge24$)\\
F14--F16 & switchings of F11 & $n=2m$, $m$ odd, $3\nmid m$ & \cite{HIK} & not defined\\
\midrule
\multicolumn{5}{@{}l}{\emph{Quadratic families in bivariate form on $\F_{2^m}^2$} \cite[Table 3]{IK}}\\
F17 & $(xy,\ x^{2^k+1}+\alpha y^{(2^k+1)2^i})$ & $\gcd(k,m)=1$, $m$ even, $\alpha$ not a cube & \cite{ZP} & not defined\\
F18 & $(xy,\ x^{2^{2k}+2^{3k}}+ax^{2^{2k}}y^{2^k}+by^{2^k+1})$ & $\gcd(k,m)=1$, $x^{2^k+1}+ax+b$ has no root in $\F_{2^m}$ & \cite{Taniguchi} & all: $k\in\{1,2,4\}$, all $d$\\
F19 & $(xy,\ x^{2^i+1}+x^{2^{i+m/2}}y^{2^{m/2}}+bxy^{2^i}+cy^{2^i+1})$ & $m$ even, $(cx^{2^i+1}+bx^{2^i}+1)^{2^{m/2}+1}+x^{2^{m/2}+1}$ has no root & \cite{CBC} & not defined\\
F20 & $(x^{2^i+1}+xy^{2^i}+y^{2^i+1},\ x^{2^{2i}+1}+x^{2^{2i}}y+y^{2^{2i}+1})$ & $\gcd(3i,m)=1$ & \cite{Gologlu} & not defined\\
F21 & $(x^{2^i+1}+xy^{2^i}+y^{2^i+1},\ x^{2^{3i}}y+xy^{2^{3i}})$ & $\gcd(3i,m)=1$, $m$ odd & \cite{Gologlu} & not defined\\
F22 & $(x^3+xy^2+y^3+xy,\ x^5+x^4y+y^5+xy+x^2y^2)$ & $\gcd(3,m)=1$ & \cite{LZLQ} & not defined\\
F23 & $(x^{q+1}+By^{q+1},\ x^ry+\frac{B}{a}xy^r)$ & $q=2^k$, $r=2^{k+m/2}$, $m\equiv2\pmod4$, $\gcd(k,m)=1$, $a\in\F_{2^{m/2}}^*$, $B$ not a cube, $B^{q+r}\ne a^{q+1}$ & \cite{GK} & not defined\\
F24 & $(x^{q+1}+xy^q+\alpha y^{q+1},\ x^{q^2+1}+\alpha x^{q^2}y+(1+\alpha)^qxy^{q^2}+\alpha y^{q^2+1})$ & $q=2^k$, $\gcd(k,m)=1$, $x^{q+1}+x+\alpha$ has no root in $\F_{2^m}$ & \cite{CLV} & all: $k\in\{1,2,4\}$\\
F25 & $(x^3+xy+xy^2+\alpha y^3,\ x^5+xy+\alpha x^2y^2+\alpha x^4y+(1+\alpha)^2xy^4+\alpha y^5)$ & $x^3+x+\alpha$ has no root in $\F_{2^m}$ & \cite{CLV} & all: $19$ classes of $\alpha$\\
\midrule
\multicolumn{5}{@{}l}{\emph{Trivariate families on $\F_{2^m}^3$}}\\
LK & $(x^{q+1}+x^qz+yz^q,\ x^qz+y^{q+1},\ xy^q+y^qz+z^{q+1})$ and $(x^{q+1}+xy^q+yz^q,\ xy^q+z^{q+1},\ x^qz+y^{q+1}+y^qz)$ & $q=2^i$, $\gcd(i,m)=1$ & \cite{LK} & all: $m=6$, $i\in\{1,5\}$\\
\end{longtable}}

\emph{Families not defined for $n=18$.} The binomials F1--F2~\cite{BCLbin} need $n=pk$ with $p\in\{3,4\}$ and $\gcd(k,p)=1$. The families F7--F9~\cite{BBMM} need $n=3k$ with $\gcd(k,3)=1$. The isotopic-shift family F10~\cite{BCCCV} needs $n=3m$ with $m$ odd. The quadrinomials F11~\cite{BHK} and the functions F14--F16 of~\cite{HIK} need $m$ odd with $3\nmid m$ (or $n=10$). Among the bivariate families, Zhou--Pott (F17)~\cite{ZP} and F19~\cite{CBC} need $m$ even, G{\"o}lo{\u{g}}lu's families F20, F21~\cite{Gologlu} and the Li--Zhou--Li--Qu family F22~\cite{LZLQ} need $3\nmid m$, and F23~\cite{GK} needs $m\equiv2\pmod 4$. The extended biprojective functions of~\cite{IK} give no APN function for $m=9$~\cite[Sec.~8]{IK}, and the families of~\cite{HIK,SQL} need $3\nmid m$.

\emph{Power functions.} A quadratic APN function is CCZ-equivalent to a power function if and only if it is EA-equivalent to a Gold function~\cite[Theorem 2]{Yoshiara16}. Up to equivalence, the Gold functions on $\F_{2^{18}}$ are $x^{2^i+1}$ with $i\in\{1,5,7\}$.

\emph{Families defined for $n=18$, and the members we computed.}
\begin{itemize}
\item \emph{Hexanomials} F3~\cite{BC08}. They are EA-equivalent to the bivariate functions $[xy,(1,b,c,d)_{2^j}]$ of Carlet~\cite{Carlet11,CBC}. For $m$ odd, all Carlet functions with the same $j$ are equivalent, and $j$ and $m-j$ give equivalent functions~\cite[Thm.~5.1(d)]{GK}. So the three functions with $j\in\{1,2,4\}$ represent all of them.
\item \emph{F4, F5, F6}~\cite{BCL09a,BCL09b}:
\[x^3+a^{-1}\Tr(a^3x^9),\quad x^3+a^{-1}\Tr_3^{18}(a^3x^9+a^6x^{18}),\quad x^3+a^{-1}\Tr_3^{18}(a^6x^{18}+a^{12}x^{36}).\] Replacing $x$ by $\lambda x$ and dividing by $\lambda^3$ replaces $a$ by $a\lambda^3$, and squaring replaces $a$ by $a^2$. Since $\gcd(3,2^{18}-1)=3$, the values $a\in\{1,g\}$, with $g$ a primitive element, represent all members. We computed all six functions.
\item \emph{Taniguchi} F18~\cite{Taniguchi}. By~\cite[Theorem~4]{Taniguchi}, after a Frobenius map on the first output coordinate, the function with parameters $(k,a,b)$ is $[(1,0,a,b)_{2^k},(0,0,1,0)_{2^{2k}}]$, and by~\cite[Proposition~2]{Taniguchi} we may take $a\in\{0,1\}$. For $m$ odd, $a=0$ gives no APN function, since $\gcd(2^k+1,2^m-1)=1$ and so $x^{2^k+1}+b$ always has a root. Hence every member is linearly equivalent to some $T_{k,d}=[(1,0,1,d)_{2^k},(0,0,1,0)_{2^{2k}}]$ with $x^{2^k+1}+x+d$ rootless. Moreover $T_{k,d}$ is linearly equivalent to $T_{m-k,d'}$ for some $d'$: raising both coordinates to the power $2^{-k}$, resp.\ $2^{-2k}$, gives $[(1,1,0,d^{2^{-k}})_{\bar q},(0,1,0,0)_{\bar q^2}]$ with $\bar q=2^{m-k}$; swapping $x$ and $y$ gives $[(e,0,1,1)_{\bar q},(0,0,1,0)_{\bar q^2}]$ with $e=d^{2^{-k}}$, and the substitution $(x,y)\mapsto(\lambda x,e^{1/\bar q}\lambda y)$ followed by scaling the two output coordinates gives $T_{m-k,d'}$ with $d'=e^{1/\bar q}$. Since $\gcd(k,9)=1$, the values $k\in\{1,2,4\}$ therefore suffice. We computed all $3\cdot171=513$ functions with $k\in\{1,2,4\}$ and $d$ admissible. They give $57$ distinct spectra, one for each Frobenius orbit of $d$.
\item \emph{F24}, the CLV extension of $\cF_1$~\cite[Thm.~3]{CLV}: by~\cite[Thm.~2.4 and Thm.~3.6]{Kolsch}, the functions with $k\in\{1,2,4\}$ represent all members.
\item \emph{F25}~\cite[Thm.~4]{CLV}: we computed one $\alpha$ from each of the $19$ Frobenius orbits of admissible $\alpha$. All of them give the same spectrum.
\item \emph{F12}~\cite[Theorem 2]{ZKLPT}: $f_{i,s,a,b,c}(x)=a\Tr_9^{18}(bx^{2^i+1})+a^q\Tr_9^{18}(cx^{2^s+1})$, $q=2^9$, $a\notin\F_q$, $bc\ne0$, $\gcd(i,18)=1$, where $(s,b,c)$ satisfies one of the six conditions i)--vi) of~\cite[Theorem 2]{ZKLPT} (for instance $s=3i$, $b$ a non-cube and $c/b^{2^{2i}-2^i+1}\in\F_q^*$ in case i)). The value of $a$ is irrelevant up to linear equivalence: for $a,a'\notin\F_q$, the map $au+a^qw\mapsto a'u+a'^qw$ ($u,w\in\F_q$) is an $\F_2$-linear bijection of $\F_{2^{18}}$ that maps $f_{i,s,a,b,c}$ to $f_{i,s,a',b,c}$. Moreover $b$ and $c$ only matter up to $\F_q^*$, since multiplying $b$ or $c$ by an element of $\F_q^*$ can be undone by a linear map on the corresponding component of the output, and all six conditions only depend on the cosets $b\F_q^*$, $c\F_q^*$ (every element of $\F_q^*$ is a cube, as $\gcd(3,2^9-1)=1$). Finally $x\mapsto\lambda x$ replaces $(b,c)$ by $(b\lambda^{2^i+1},c\lambda^{2^s+1})$, and the Frobenius automorphism replaces $(b,c)$ by $(b^2,c^2)$. Writing $b=g^j$, $c=g^k$ with $0\le j,k\le512$, we enumerated, for each $i\in\{1,5,7,11,13,17\}$ and each case, all pairs $(j,k)$ satisfying the condition up to these two actions. This gives $919$ functions, all of which we computed (with $a=g$); all of them are APN. Since $x\mapsto\lambda x$ with $\lambda\in\F_q^*$ is a linear automorphism of $f_{i,s,a,b,c}$, the computation can be reduced to the directions $g^j$, $0\le j\le512$, as for biprojective functions below. The $919$ functions give $12$ distinct spectra: case i) gives the spectra of $F_{\alpha,q}$ with $k=1,2,4$ (Remark~\ref{rem:F12}); cases ii)--iv) give those of F24; case v) gives those of the Carlet functions; and case vi) gives those of the Gold functions. The octanomials of~\cite[Remark 3]{ZKLPT} give Taniguchi spectra (Table~\ref{tab:tani}), in accordance with~\cite{ZKLPT}.
\item \emph{F13}~\cite{LZLQ}: $f_{s,\mu,v}(z)=L(z)^{2^6+1}+vz^{2^6+1}$ on $\F_{2^{18}}=\F_{2^{3\cdot6}}$, with $L(z)=z^{2^{6+s}}+\mu z^{2^s}+z$, $\gcd(s,6)=1$, $v\in\F_{2^6}^*$, $\mu^{2^{12}+2^6+1}\ne1$, and $L$ a permutation~\cite[Theorem 3]{LZLQ}. Since the exponents $2^s$ and $2^{6+s}$ act on $\F_{2^{18}}$, the function depends on $s$ modulo $18$, so $s\in\{1,5,7,11,13,17\}$; we found no equivalence between members with different values of $s$. For each $s$ there are $73710$ admissible $\mu$. The Frobenius automorphism maps $f_{s,\mu,v}$ to $f_{s,\mu^2,v^2}$, which leaves $4102$ orbits of $\mu$. We found no further reduction. Scalings $z\mapsto\lambda z$, combined with scalar multiples of $L$, preserve the shape $z^{2^{6+s}}+\mu z^{2^s}+z$ only for $\lambda=1$, because $\gcd(2^{6+s}-1,2^{18}-1)=1$. Computations show that $v$ affects the spectrum (Table~\ref{tab:od}). The question of equivalences within F13 is open~\cite{LZLQ}. Hence F13 has $1548204=6\cdot258034$ members up to the Frobenius action, too many to compute all their spectra. Instead we used the following certificate. None of the spectra of our six functions contains a value $c\ge24$ (Table~\ref{tab:od}). So a function $F$ for which some pair $(a,b)$ satisfies $\delta_\pi(a,b)\ge24$ is inequivalent to all six. For each of the $1548204$ members we computed $\pi_F$ and the rows $\delta_\pi(a,\cdot)$ for pseudo-random directions $a$ until such a pair was found. A certificate was found for every member, in all cases after a few rows, and every member was verified to be APN. 
\item \emph{Li--Kaleyski}~\cite{LK}: the two trivariate families on $\F_{2^6}^3$, with $q=2^i$, $i\in\{1,5\}$.
\end{itemize}

\subsection{Results}
We computed $\mathcal D$ exhaustively for all the functions above and for the following members of our families:
\begin{itemize}
\item $F_{\alpha,q}$ with $k=1$ ($\alpha\in\{3,11\}$), $k=2$ ($\alpha=3$), $k=4$ ($\alpha=7$) and $k=8$ ($\alpha=3$);
\item $\cG_{e,\alpha}$ for $e\in\{0,1\}$ and $\alpha\in\{7,15\}$, which are admissible for $\sigma=16$;
\item $F^{\mathrm{sw}}_\alpha$ of Theorem~\ref{thmD} with $\alpha\in\{3,5\}$.
\end{itemize}
We used $\F_{2^9}=\F_2[x]/(x^9+x^4+1)$, $\F_{2^6}=\F_2[x]/(x^6+x+1)$ and $\F_{2^{18}}=\F_2[x]/(x^{18}+x^7+1)$, and denote field elements by their integer representation, so that $g=2$. All functions were verified to be APN during the computation. For non-biprojective functions the computation runs over all $2^{36}$ pairs. For a biprojective function $F$, the automorphisms $\zeta_a\in Z$ satisfy $\pi_F\circ(aI_2)=L_a\circ\pi_F$ for a linear bijection $L_a$, so the row of $\mathcal D$ for the direction $aA$ is a permutation of the row for $A$. Hence it suffices to compute the rows for the $2^9+1$ points of $\mathbb P^1(\F_{2^9})$ and multiply by $2^9-1$. Table~\ref{tab:od} lists the number of pairs $(a,b)$ with $\delta_\pi(a,b)=c$ for $c\ge10$.

\begin{table}[!htbp]
\centering\scriptsize
\begin{tabular}{@{}>{\raggedright\arraybackslash}p{3.7cm}rrrr>{\raggedright\arraybackslash}p{4.6cm}@{}}
\toprule
Function & $c=10$ & $c=12$ & $c=14$ & $c=16$ & $c\ge18$ \\
\midrule
$F_{\alpha,q}$, $k=1$ (both $\alpha$; also $k=8$) & 10113201 & 924399 & 137970 & 13797 & -- \\
$F_{\alpha,q}$, $k=2$ & 11313540 & 1020978 & 41391 & 0 & -- \\
$F_{\alpha,q}$, $k=4$ & 10996209 & 827820 & 82782 & 0 & -- \\
$\cG_{0,\alpha}$ (both $\alpha$) & 10868769 & 905418 & 66096 & 4428 & 18:324, 20:54, 22:27\\
$\cG_{1,\alpha}$ (both $\alpha$) & 10828728 & 903096 & 67365 & 4104 & 18:297\\
$F^{\mathrm{sw}}_\alpha$ (both $\alpha$) & 10835586 & 896643 & 65907 & 4158 & 18:189\\
\midrule
Gold $x^3$ & 0 & 0 & 0 & 0 & -- \\
Gold $x^{33}$ & 7077861 & 2359287 & 1572858 & 0 & -- \\
Gold $x^{129}$ & 7077861 & 0 & 0 & 0 & -- \\
F3 / Carlet, $j=1$ & 11189367 & 965790 & 110376 & 0 & -- \\
F3 / Carlet, $j=2$ & 10872036 & 689850 & 110376 & 13797 & -- \\
F3 / Carlet, $j=4$ & 10527111 & 772632 & 96579 & 13797 & -- \\
F4, $a=1$ & 11985381 & 949203 & 64332 & 3375 & 18:387, 20:54, 26:18 \\
F4, $a=g$ & 11980629 & 946809 & 60075 & 3375 & 18:189, 20:27 \\
F5, $a=1$ & 11089503 & 942867 & 74169 & 5589 & 18:630, 20:162, 26:18 \\
F5, $a=g$ & 11055825 & 928800 & 68553 & 3969 & 18:351, 20:27 \\
F6, $a=1$ & 11086065 & 945630 & 71748 & 6102 & 18:783, 20:198, 22:81, 24:81, 26:18 \\
F6, $a=g$ & 11078937 & 938952 & 67311 & 4941 & 18:270, 20:54, 22:27 \\
F12 & \multicolumn{5}{l}{case i): equivalent to $F_{\alpha,q}$ (Theorem~\ref{thm:ZKLPT}); ii)--iv): spectra of F24; v): Carlet; vi): Gold} \\
F18 & \multicolumn{5}{l}{$57$ spectra, see Table~\ref{tab:tani} in Appendix~\ref{app:symb}} \\
F13, $s=1$, $\mu=g$, $v=1$ (also $\mu=g^2+g+1$) & 11128754 & 953050 & 87640 & 47271 & 18:61404, 20:58009, 22:42336, 24:24255, 26:12124, 28:5208, 30:1638, 32:693, 34:357, 36:126\\
F13, $s=1$, $\mu=g$, $v=242800$ & 11097135 & 943194 & 84910 & 46781 & 18:60270, 20:58107, 22:42133, 24:24745, 26:12026, 28:5215, 30:2072, 32:672, 34:203, 36:84, 38:21, 40:7\\
F13, $s=1$, $\mu=g$, $v=260229$ & 11115797 & 947191 & 83468 & 47054 & 18:61145, 20:58331, 22:42651, 24:24850, 26:11774, 28:4984, 30:1729, 32:700, 34:203, 36:77, 38:7, 42:7\\
F13, $s=1$, $\mu=g$, $v=139515$ & 11120305 & 950971 & 84756 & 48160 & 18:62097, 20:57708, 22:42077, 24:24157, 26:11151, 28:4620, 30:1911, 32:546, 34:238, 36:35, 38:14, 40:7, 44:7\\
F13, $s=5$, $\mu=g$, $v=1$ & 11126528 & 938903 & 85260 & 46214 & 18:60606, 20:61502, 22:41664, 24:22995, 26:11165, 28:5145, 30:2583, 32:679, 34:273, 36:168\\
F13, $s=5$, $\mu\in\{g+1,g^2+1\}$, $v=1$ & 11101489 & 950852 & 82775 & 47334 & 18:61509, 20:56455, 22:43407, 24:25011, 26:12166, 28:4683, 30:1995, 32:546, 34:294, 36:84\\
F24, $k=1$ & 11396322 & 1117557 & 27594 & 0 & -- \\
F24, $k=2$ & 10389141 & 1076166 & 82782 & 0 & -- \\
F24, $k=4$ & 10982412 & 979587 & 41391 & 0 & -- \\
F25 (all $19$ classes of $\alpha$) & 10854918 & 896211 & 62910 & 4185 & 18:162 \\
LK, $(1,i{=}1)$ and $(2,i{=}5)$ & 11353986 & 1015623 & 79758 & 48951 & 18:80703, 20:59535, 22:38556, 24:10584, 26:10584, 28:9261, 44:441\\
LK, $(1,i{=}5)$ and $(2,i{=}1)$ & 11261376 & 973728 & 77427 & 57267 & 18:68796, 20:74088, 22:44982, 24:5292, 26:10143, 28:7938, 34:1323, 36:189, 42:189\\
\bottomrule
\end{tabular}
\caption{Ortho-derivative differential spectra on $\F_2^{18}$: number of pairs $(a,b)$ with $\delta_\pi(a,b)=c$, for $c\ge10$ (all values are exact; ``--'' means that no $c\ge18$ occurs). Field elements are given by their integer representation, $g=2$. For LK, $(\ell,i)$ denotes the $\ell$-th family of~\cite{LK} with $q=2^i$.}\label{tab:od}
\end{table}

\begin{corollary}\label{cor:n18}
On $\F_2^{18}$, the three functions $F_{\alpha,q}$ ($k=1,2,4$), the two functions $\cG_{e,\alpha}$ ($e=0,1$) and the function $F^{\mathrm{sw}}_\alpha$ are pairwise CCZ-inequivalent.
\begin{enumerate}[label=(\alph*)]
\item The functions $\cG_{0,\alpha}$, $\cG_{1,\alpha}$ and $F^{\mathrm{sw}}_\alpha$ are not CCZ-equivalent to any member of the known infinite families of APN functions defined on $\F_2^{18}$ listed in Table~\ref{tab:fam}.
\item The functions $F_{\alpha,q}$ are CCZ-equivalent to the members of F12 in case i) of~\cite[Theorem 2]{ZKLPT} (Theorem~\ref{thm:ZKLPT}), and to no member of the other families of Table~\ref{tab:fam}.
\end{enumerate}
\end{corollary}
\begin{proof}
All $87$ distinct spectra obtained were compared in full; the six spectra of our functions are pairwise distinct, and the only other functions sharing one of them are the members of F12 in case i). For F3, F4--F6, F12, F18, F24, F25, the families of~\cite{LK} and the Gold functions the computed members represent all members of the family up to equivalence, as explained above (for F25, one member of each Frobenius class of $\alpha$ was computed, and members in the same class are equivalent via the Frobenius automorphism). Power functions are covered by~\cite[Theorem 2]{Yoshiara16}. For F13 every member has a certificate, as described above.
\end{proof}

\begin{remark}\label{rem:F12}
For $m=9$ the spectra of the members of F12 in case i) coincide with those of $F_{\alpha,q}$ for $k=1,2,4$, as predicted by Theorem~\ref{thm:ZKLPT}; we also checked the equivalence of Theorem~\ref{thm:ZKLPT} numerically on the coefficient level for all odd $i<18$ coprime to $18$. The members of F12 in cases ii)--iv) have the spectra of F24 (the CLV extension of $\cF_1$, which, unlike the family of~\cite{ZKLPT}, is also defined for even $m$), those in case v) the spectra of the Carlet functions, and those in case vi) the spectra of the Gold functions $x^3$, $x^{33}$ and $x^{129}$.
\end{remark}

Corollary~\ref{cor:newF2} also covers the extension of $\cF_2$ against all biprojective families for every odd $m\ge9$ with $3\mid m$.

Equal spectra for $\alpha\in\{3,11\}$, for $k=1$ and $k=8\equiv-1$, and for $\alpha\in\{7,15\}$ are consistent with Theorem~\ref{thmC} and Remark~\ref{rem:J3}. All $19$ Frobenius classes of admissible $\alpha$ in F25 give the same spectrum. This supports the expectation that $\alpha$ does not affect the CCZ-class in that family either, which is related to~\cite[Problem 1]{CLV}.

\begin{remark}[$m=3$]
For $m=3$ the map $x\mapsto x^{q^3}$ is the identity, so $F_\alpha$ is $(q,1)$-biprojective. It is APN, and its ortho-derivative spectrum is $\{0^{2583},2^{1008},4^{378},8^{63}\}$. This differs from that of the Gold function, $\{0^{2205},2^{1764},8^{63}\}$, and from that of the Kim function, $\{0^{2373},2^{1428},4^{168},8^{63}\}$.
\end{remark}

\section{Open problems}\label{sec:open}
\begin{enumerate}
\item Determine the CCZ-classes of the family $\cG_{e,\alpha}$ for general $m$ with $3\mid m$, and its Walsh spectrum. The order-$3$ automorphism argument of Section~\ref{sec:walsh} does not apply directly because of the non-biprojective perturbation.
\item Prove that the CCZ-class of the family of~\cite[Theorem~4]{CLV} does not depend on $\alpha$, as Table~\ref{tab:od} suggests for $m=9$, our computations for $m=6$ suggest, and the computations of~\cite[Sec.~7]{IK} suggest for $m\in\{4,7,8,10\}$. The same question arises for $F^{\mathrm{sw}}_\alpha$ (Remark~\ref{rem:sw}).

\item Extend the switching series $\IG_s,\IGp_s$ of~\cite{IK} with $1<s<\frac{m-1}2$ to admissible $\alpha$, so as to cover $3\mid m$; the first open case is $m=9$, $s=2$. For $s=1$ this is done by~\cite[Theorem~4]{CLV} and Theorem~\ref{thmD}, and for $s=\frac{m-1}2$ by Theorem~\ref{thmE}.
\item Show that, for $m$ odd, cases ii)--iv) of~\cite[Theorem 2]{ZKLPT} are equivalent to members of the CLV extension of $\cF_1$ (F24), as the spectra for $m=9$ suggest, for instance by the bivariate method of Section~\ref{sec:ZKLPT}. Note that the relative-trace construction of~\cite{ZKLPT} requires $m$ odd, since $\{1,\omega\}$ must be a basis of $\F_{2^{2m}}$ over $\F_{2^m}$, whereas F24 is APN for every $m$ with $\gcd(k,m)=1$~\cite[Theorem~3]{CLV}. So an equivalence would identify these cases with the odd-$m$ part of F24 only; for even $m$ the CLV family has no counterpart in~\cite{ZKLPT}. The same holds for case i) and $F_{\alpha,q}$, which is APN only for $m$ odd (Remark~\ref{rem:F2gcd}).
\item Find other families whose dependence on $3\nmid m$ comes from the order-$3$ matrix $\left(\begin{smallmatrix}0&1\\1&1\end{smallmatrix}\right)$. The replacement by $M_\alpha$ is likely to extend them as well.
\end{enumerate}

\appendix
\section{Computer verification}\label{app:symb}

\paragraph{Taniguchi functions on $\F_2^{18}$.}
Table~\ref{tab:tani} lists the $57$ distinct ortho-derivative spectra of the Taniguchi functions $[(1,0,1,d)_{2^k},(0,0,1,0)_{2^{2k}}]$ on $\F_2^{18}$, $k\in\{1,2,4\}$, $d$ admissible. For each spectrum we give the smallest $d$ and the number of admissible $d$ giving it; no value $c\ge20$ occurs. The spectra marked $\ast$ are those of the octanomials of~\cite[Remark 3]{ZKLPT}.

{\footnotesize
\begin{longtable}{@{}rrrrrrrrrc@{}}
\caption{Ortho-derivative spectra of the Taniguchi functions on $\F_2^{18}$ (entries $c\ge10$).}\label{tab:tani}\\
\toprule
\# & $k$ & $d$ & $\#d$ & $c=10$ & $c=12$ & $c=14$ & $c=16$ & $c=18$ & F12\\
\midrule
\endfirsthead
\toprule
\# & $k$ & $d$ & $\#d$ & $c=10$ & $c=12$ & $c=14$ & $c=16$ & $c=18$ & F12\\
\midrule
\endhead
1 & 1 & 3 & 9 & 10824002 & 928998 & 65408 & 3066 & 0 & $\ast$\\
2 & 1 & 6 & 9 & 10908828 & 920822 & 65408 & 5621 & 0 & $\ast$\\
3 & 1 & 11 & 9 & 10846997 & 912646 & 65919 & 6643 & 0 & $\ast$\\
4 & 1 & 15 & 9 & 10670191 & 927465 & 62853 & 2044 & 1533 & $\ast$\\
5 & 1 & 22 & 9 & 10985478 & 891695 & 62342 & 4088 & 0 & $\ast$\\
6 & 1 & 24 & 9 & 10824513 & 926954 & 58254 & 4599 & 511 & $\ast$\\
7 & 1 & 26 & 9 & 10743264 & 913157 & 70518 & 2044 & 0 & $\ast$\\
8 & 1 & 30 & 9 & 10946131 & 866656 & 68474 & 6132 & 511 & $\ast$\\
9 & 1 & 36 & 9 & 10985989 & 922355 & 65408 & 4599 & 0 & $\ast$\\
10 & 1 & 43 & 9 & 10943065 & 922866 & 70007 & 1533 & 0 & $\ast$\\
11 & 1 & 45 & 9 & 10899630 & 901915 & 54677 & 2044 & 0 & $\ast$\\
12 & 1 & 46 & 9 & 10860283 & 966301 & 59787 & 3066 & 511 & $\ast$\\
13 & 1 & 56 & 9 & 10817359 & 925932 & 66430 & 4599 & 511 & $\ast$\\
14 & 1 & 67 & 9 & 10765748 & 870233 & 66430 & 4088 & 0 & $\ast$\\
15 & 1 & 100 & 9 & 10817870 & 913668 & 64897 & 4088 & 0 & $\ast$\\
16 & 1 & 116 & 9 & 10858750 & 955059 & 64386 & 3577 & 511 & $\ast$\\
17 & 1 & 117 & 9 & 10883278 & 903959 & 86359 & 7154 & 0 & $\ast$\\
18 & 1 & 154 & 9 & 10739176 & 943817 & 64386 & 5110 & 0 & $\ast$\\
19 & 1 & 155 & 9 & 10843420 & 904981 & 56721 & 5110 & 0 & $\ast$\\
20 & 2 & 3 & 9 & 10652817 & 910602 & 71029 & 6132 & 0 & \\
21 & 2 & 6 & 9 & 10857728 & 893228 & 73073 & 2555 & 511 & \\
22 & 2 & 7 & 9 & 10708005 & 889651 & 62853 & 4088 & 0 & \\
23 & 2 & 10 & 9 & 10917515 & 872277 & 73073 & 4599 & 511 & \\
24 & 2 & 13 & 9 & 10834222 & 877898 & 53144 & 5621 & 0 & \\
25 & 2 & 14 & 9 & 10871014 & 934108 & 61831 & 4599 & 0 & \\
26 & 2 & 25 & 9 & 10693186 & 913668 & 66430 & 2555 & 0 & \\
27 & 2 & 33 & 9 & 10956862 & 926443 & 68985 & 3577 & 511 & \\
28 & 2 & 37 & 9 & 10829623 & 896805 & 66430 & 5110 & 511 & \\
29 & 2 & 42 & 9 & 10687565 & 915712 & 72051 & 4088 & 0 & \\
30 & 2 & 46 & 9 & 10748374 & 875854 & 59787 & 5110 & 0 & \\
31 & 2 & 67 & 9 & 10923647 & 977543 & 61320 & 2044 & 511 & \\
32 & 2 & 75 & 9 & 10935911 & 922866 & 66430 & 6132 & 0 & \\
33 & 2 & 94 & 9 & 10847508 & 911113 & 68985 & 511 & 511 & \\
34 & 2 & 101 & 9 & 10782100 & 895783 & 58765 & 4088 & 0 & \\
35 & 2 & 124 & 9 & 10797430 & 922866 & 64897 & 4599 & 0 & \\
36 & 2 & 125 & 9 & 10783122 & 884541 & 62853 & 4088 & 0 & \\
37 & 2 & 155 & 9 & 10871014 & 947905 & 65919 & 3066 & 0 & \\
38 & 2 & 179 & 9 & 10867437 & 884541 & 62853 & 4599 & 1022 & \\
39 & 4 & 7 & 9 & 10848530 & 915201 & 68474 & 1533 & 511 & \\
40 & 4 & 15 & 9 & 10878679 & 906514 & 61320 & 5621 & 0 & \\
41 & 4 & 18 & 9 & 10967593 & 901404 & 49056 & 2044 & 0 & \\
42 & 4 & 22 & 9 & 10775457 & 928998 & 72051 & 5621 & 0 & \\
43 & 4 & 23 & 9 & 10789254 & 911624 & 80227 & 3066 & 511 & \\
44 & 4 & 25 & 9 & 10787721 & 911624 & 63364 & 6132 & 511 & \\
45 & 4 & 37 & 9 & 10844442 & 931553 & 61320 & 7154 & 0 & \\
46 & 4 & 40 & 9 & 10885833 & 921844 & 68985 & 4088 & 1022 & \\
47 & 4 & 43 & 9 & 10880723 & 893739 & 65408 & 7154 & 0 & \\
48 & 4 & 45 & 9 & 10878168 & 940240 & 61320 & 5110 & 0 & \\
49 & 4 & 47 & 9 & 10784655 & 918778 & 67452 & 5621 & 1022 & \\
50 & 4 & 48 & 9 & 10734577 & 908558 & 66430 & 3066 & 511 & \\
51 & 4 & 57 & 9 & 10775968 & 931553 & 64386 & 2044 & 0 & \\
52 & 4 & 66 & 9 & 10718736 & 912646 & 68474 & 6132 & 0 & \\
53 & 4 & 74 & 9 & 10797941 & 896294 & 65919 & 7665 & 1533 & \\
54 & 4 & 75 & 9 & 10866926 & 907536 & 62853 & 4599 & 1022 & \\
55 & 4 & 95 & 9 & 10857728 & 899360 & 67452 & 3066 & 1022 & \\
56 & 4 & 116 & 9 & 10921603 & 894250 & 68985 & 4599 & 0 & \\
57 & 4 & 124 & 9 & 10801518 & 911113 & 58254 & 4599 & 0 & \\
\bottomrule
\end{longtable}}

\section{A self-contained proof of Theorem~\ref{thmE}}\label{app:thmE}

In this appendix we prove that no matrix satisfies conditions (a)--(d) of Proposition~\ref{prop:alphafree}. This completes the proof of Theorem~\ref{thmE} given in Section~\ref{sec:sql} without using~\cite{SQL}. The strategy (diagonalise $S$ and compare its eigenlines with their Frobenius images) follows~\cite[Lemma~4]{SQL}, but the computation below is organised around closed formulas for the eigenvalues, and it treats the parameter $e$, all admissible $\alpha$ and $m=3$ at once.

Throughout, $m\ge3$ is odd, $s=\frac{m-1}2$, $\sigma=2^s$, $K=\F_{2^m}$ and $L=\F_{2^{2m}}$. We use the letter $\sigma$ also for the automorphism $x\mapsto x^{2^s}$ of $L$, and we write $\bar x=x^{2^m}$ for the conjugate of $x\in L$ over $K$. Both act entrywise on vectors and matrices, and they commute. For $T\in K$ put $b=t_s(T)$ and $\delta=\Tr(T)$, as in Proposition~\ref{prop:alphafree}.

\begin{lemma}\label{lem:B1}
\begin{enumerate}[label=(\roman*)]
\item $b^2+b=T^\sigma+T$ and $b^\sigma+b=T^{\sigma^2}+\delta$.
\item If $z\in L$ satisfies $z^2+z=T$, then $z^\sigma+z=b$. Such $z$ lies in $K$ if $\delta=0$, and satisfies $\bar z=z+1$ if $\delta=1$.
\item On $L$, $\sigma^m$ is the identity if $s$ is even, and $\sigma^m(x)=\bar x$ if $s$ is odd.
\end{enumerate}
\end{lemma}
\begin{proof}
(i) Both sums telescope: $b^2+b=\sum_{j=0}^{s-1}(T^{2^{j+1}}+T^{2^j})=T^{2^s}+T$, and $b^\sigma+b=\sum_{j=0}^{2s-1}T^{2^j}=\Tr(T)+T^{2^{m-1}}$, since $2s=m-1$. Finally $T^{2^{m-1}}=T^{\sigma^2}$.
(ii) We have $z^\sigma+z=\sum_{j=0}^{s-1}(z^2+z)^{2^j}=t_s(T)$. The equation $z^2+z=T$ has its roots in $K$ if and only if $\Tr(T)=0$. Otherwise its two roots $z,z+1$ lie in $L\setminus K$ and are conjugate.
(iii) The automorphism $\sigma^m$ of $L$ is $x\mapsto x^{2^{sm}}$, and $sm\equiv0$ or $m\pmod{2m}$ according as $s$ is even or odd, because $m$ is odd.
\end{proof}

For $S\in\GL(2,K)$ consider the $\sigma$-semilinear map $\Phi_S(v)=Sv^{(\sigma)}$ on $L^2$ and the twisted norm $\cN=\cN_\sigma(S)=SS^{(\sigma)}\cdots S^{(\sigma^{m-1})}\in\GL(2,K)$. As in the proof of Lemma~\ref{lem:twnorm}(i),
\begin{equation}\label{eq:Phim}
 \Phi_S^m(v)=\cN\,v^{(\sigma^m)}\qquad(v\in L^2).
\end{equation}
If $\cN$ has characteristic polynomial $X^2+X+1$, its eigenvalues are the elements of $\F_4\setminus\F_2$. Since $m$ is odd, these do not lie in $K$, so
\begin{equation}\label{eq:noK}
 \cN\ \text{has no eigenvalue in }K;\ \text{in particular }\cN w\ne w\ \text{for every }w\in L^2\setminus\{0\}.
\end{equation}
Consequently, \emph{$\Phi_S$ preserves no line $Kv\subseteq K^2$}. Indeed, if $\Phi_S(v)=\mu v$ with $0\ne v\in K^2$, then $\Phi_S^m(v)=\mu\mu^\sigma\cdots\mu^{\sigma^{m-1}}v$, while $\Phi_S^m(v)=\cN v$ by~\eqref{eq:Phim}, since $\sigma^m$ is the identity on $K$. This contradicts~\eqref{eq:noK}.

\begin{proposition}\label{prop:B}
Let $T\in K^*$ and $e\in\F_2$. There is no $S\in\GL(2,K)$ satisfying conditions (a)--(d) of Proposition~\ref{prop:alphafree}.
\end{proposition}
\begin{proof}
Suppose $S=\left(\begin{smallmatrix}s_1&s_2\\s_3&s_4\end{smallmatrix}\right)$ satisfies (a)--(d). Put $\beta=b+e\delta\in K$. Since $e\delta\in\F_2$, Lemma~\ref{lem:B1}(i) gives $\beta^2+\beta=T^\sigma+T$ and $\beta^\sigma+\beta=T^{\sigma^2}+\delta$. Hence (a)--(c) read
\begin{equation}\label{eq:abc}
 \tr S=\frac{\beta}{T},\qquad \det S=1+\frac{\beta^2+\beta}{T},\qquad \tr\bigl(SS^{(\sigma)}\bigr)=\frac{\beta^\sigma+\beta}{T}.
\end{equation}
The parameter $e$ now enters only through $\beta$.

\emph{Step 1: $\beta=0$.} Then $T^\sigma=T$, so $T=1$, and~\eqref{eq:abc} gives $\tr S=0$ and $\det S=1$. So $S=I+R$ with $R^2=0$ by the Cayley--Hamilton theorem. If $R=0$, then $\Phi_S(v)=v^{(\sigma)}$ fixes $\binom10$, which is impossible. So $R$ has rank one, and $R=u\,w^{\mathsf T}$ with $w=\binom{w_1}{w_2}\ne0$ and $u=\lambda\binom{w_2}{w_1}$, $\lambda\in K^*$, because $w^{\mathsf T}u=0$. Since $\tr S=\tr S^{(\sigma)}=0$, we get
\[
 \tr\bigl(SS^{(\sigma)}\bigr)=\tr\bigl(RR^{(\sigma)}\bigr)=\bigl(w^{\mathsf T}u^{(\sigma)}\bigr)\bigl(w^{(\sigma)\mathsf T}u\bigr)=\lambda^{\sigma+1}\bigl(w_1w_2^\sigma+w_1^\sigma w_2\bigr)^2 .
\]
By~\eqref{eq:abc} this vanishes. So $w^{(\sigma)}$ is proportional to $w$, and the line $\ker R=K\binom{w_2}{w_1}$ is mapped to itself by $v\mapsto v^{(\sigma)}$. For $v\in\ker R$ we then have $\Phi_S(v)=v^{(\sigma)}+Rv^{(\sigma)}=v^{(\sigma)}\in\ker R$. Thus $\Phi_S$ preserves a $K$-line, a contradiction.

\emph{Step 2: the eigenvalues for $\beta\ne0$.} Put $\kappa=\beta/T\ne0$ and let $z\in L$ be a root of $z^2+z=T$; note $z\ne0,1$. Substituting $X=1+\kappa Y$ in the characteristic polynomial $X^2+\kappa X+1+(\beta^2+\beta)/T$ of $S$ gives $\kappa^2\bigl(Y^2+Y+T\bigr)$. So the eigenvalues of $S$ are $\lambda_1=1+\kappa z$ and $\lambda_2=1+\kappa(z+1)$, and they are distinct. Since $z/T=1/(z+1)$, $(z+1)/T=1/z$ and $\beta=z^\sigma+z+e\delta$ by Lemma~\ref{lem:B1}(ii),
\begin{equation}\label{eq:lambdas}
 \lambda_1=\frac{z^\sigma+1+e\delta}{z+1},\qquad \lambda_2=\frac{z^\sigma+e\delta}{z}.
\end{equation}
Let $q_1,q_2\in L^2$ be eigenvectors, $Sq_i=\lambda_iq_i$, and put $Q=(q_1\ q_2)$. Define $\Gamma=Q^{-1}Q^{(\sigma)}=(\gamma_{ij})$, that is,
\begin{equation}\label{eq:Gamma}
 q_1^{(\sigma)}=\gamma_{11}q_1+\gamma_{21}q_2,\qquad q_2^{(\sigma)}=\gamma_{12}q_1+\gamma_{22}q_2 .
\end{equation}

\emph{Step 3: condition (c).} Write $D=\mathrm{diag}(\lambda_1,\lambda_2)$ and $\varepsilon=\det\Gamma=\gamma_{11}\gamma_{22}+\gamma_{12}\gamma_{21}$. Since $S^{(\sigma)}=Q^{(\sigma)}D^{(\sigma)}Q^{(\sigma)-1}$, we have $\tr(SS^{(\sigma)})=\tr(D\,\Gamma D^{(\sigma)}\Gamma^{-1})$, and a direct computation gives
\[
 \tr\bigl(SS^{(\sigma)}\bigr)=\frac{\gamma_{11}\gamma_{22}}{\varepsilon}\bigl(\lambda_1^{\sigma+1}+\lambda_2^{\sigma+1}\bigr)+\frac{\gamma_{12}\gamma_{21}}{\varepsilon}\bigl(\lambda_1\lambda_2^\sigma+\lambda_2\lambda_1^\sigma\bigr)
 =\frac{\gamma_{11}\gamma_{22}}{\varepsilon}\,\kappa^{\sigma+1}+\bigl(\lambda_1\lambda_2^\sigma+\lambda_2\lambda_1^\sigma\bigr),
\]
where we used $\lambda_1^{\sigma+1}+\lambda_2^{\sigma+1}=(\lambda_1+\lambda_2)^{\sigma+1}+\lambda_1\lambda_2^\sigma+\lambda_2\lambda_1^\sigma$ and $\lambda_1+\lambda_2=\kappa$. Moreover, by Lemma~\ref{lem:B1}(ii),
\[
 \lambda_1\lambda_2^\sigma+\lambda_2\lambda_1^\sigma=\kappa+\kappa^\sigma+\kappa^{\sigma+1}\bigl(z(z+1)^\sigma+(z+1)z^\sigma\bigr)=\kappa+\kappa^\sigma+\kappa^{\sigma+1}b .
\]
Insert this into the third equation of~\eqref{eq:abc}, multiply by $T^{\sigma+1}/\beta^{\sigma+1}$ and use $T^\sigma+T=\beta^2+\beta$. This gives $\gamma_{11}\gamma_{22}/\varepsilon+b=\beta+1$, that is,
\begin{equation}\label{eq:cGamma}
 \gamma_{11}\gamma_{22}=(1+e\delta)\,\varepsilon,\qquad\text{equivalently}\qquad \gamma_{12}\gamma_{21}=e\delta\,\varepsilon .
\end{equation}

\emph{Step 4: $\delta=0$.} Then $z\in K$, so $\lambda_1,\lambda_2\in K$, and we may take $q_1,q_2\in K^2$. By~\eqref{eq:cGamma}, $\gamma_{12}\gamma_{21}=0$. Say $\gamma_{21}=0$; the case $\gamma_{12}=0$ is symmetric. Then $q_1^{(\sigma)}=\gamma_{11}q_1$, so $\Phi_S(q_1)=\gamma_{11}\lambda_1q_1$ and $\Phi_S$ preserves the $K$-line $Kq_1$. This is a contradiction.

In the remaining steps $\delta=1$. Then $z\notin K$ and $\bar z=z+1$, so $\bar\lambda_1=\lambda_2$ by Step~2, and we take $q_2=\bar q_1$ (indeed $S\bar q_1=\overline{Sq_1}=\bar\lambda_1\bar q_1$). Applying the bar to~\eqref{eq:Gamma} gives $\gamma_{12}=\bar\gamma_{21}$ and $\gamma_{22}=\bar\gamma_{11}$. So either both of $\gamma_{11},\gamma_{22}$ vanish or neither does, and the same holds for $\gamma_{12},\gamma_{21}$.

\emph{Step 5: $\delta=1$, $e=0$.} By~\eqref{eq:cGamma}, $\gamma_{12}=\gamma_{21}=0$. So $q_1^{(\sigma)}=\gamma q_1$ with $\gamma=\gamma_{11}$, and by induction $q_1^{(\sigma^m)}=\gamma\gamma^\sigma\cdots\gamma^{\sigma^{m-1}}q_1$.
If $s$ is odd, then $q_1^{(\sigma^m)}=\bar q_1=q_2$ by Lemma~\ref{lem:B1}(iii). But $q_2$ is not a multiple of $q_1$, a contradiction.
If $s$ is even, then $\sigma^m$ is the identity on $L$, so $\prod_{i<m}\gamma^{\sigma^i}=1$. By~\eqref{eq:lambdas}, $\lambda_1=(z+1)^\sigma/(z+1)$, hence $\prod_{i<m}\lambda_1^{\sigma^i}=(z+1)^{\sigma^m}/(z+1)=1$. Since $\Phi_S(q_1)=\gamma\lambda_1q_1$, we get $\Phi_S^m(q_1)=q_1$. On the other hand $\Phi_S^m(q_1)=\cN q_1$ by~\eqref{eq:Phim}, so $\cN q_1=q_1$. This contradicts~\eqref{eq:noK}.

\emph{Step 6: $\delta=1$, $e=1$.} By~\eqref{eq:cGamma}, $\gamma_{11}=\gamma_{22}=0$. So $q_1^{(\sigma)}=\gamma q_2$ with $\gamma=\gamma_{21}$, and $q_2^{(\sigma)}=\overline{q_1^{(\sigma)}}=\bar\gamma q_1$. Hence $q_1^{(\sigma^j)}$ is a multiple of $q_1$ for even $j$ and of $q_2$ for odd $j$.
If $s$ is even, then $q_1=q_1^{(\sigma^m)}$ is a multiple of $q_2$, because $m$ is odd. This is a contradiction.
If $s$ is odd, consider the automorphism $\theta(x)=\bar x^{\,\sigma}$ of $L$ and the $\theta$-semilinear map $\Psi(v)=Sv^{(\theta)}=\overline{\Phi_S(v)}$. By Lemma~\ref{lem:B1}(iii), $\theta^m(x)=\overline{\sigma^m(x)}=\bar{\bar x}=x$, since $m$ is odd, so $\theta^m=\mathrm{id}$. Since $S$ has entries in $K$, $S^{(\theta^i)}=S^{(\sigma^i)}$, and as in~\eqref{eq:Phim} we get $\Psi^m(v)=\cN v^{(\theta^m)}=\cN v$. Now $q_1^{(\theta)}=\overline{\gamma q_2}=\bar\gamma q_1$, so $\Psi(q_1)=\bar\gamma\lambda_1q_1$ and $\Psi^m(q_1)=\prod_{i<m}(\bar\gamma\lambda_1)^{\theta^i}\,q_1$. Applying $\theta^m=\mathrm{id}$ to $q_1^{(\theta)}=\bar\gamma q_1$ gives $\prod_{i<m}\bar\gamma^{\theta^i}=1$. By~\eqref{eq:lambdas} and $z+1=\bar z$, we have $\lambda_1=z^\sigma/\bar z=\overline{z^\theta/z}$, so $\prod_{i<m}\lambda_1^{\theta^i}=\overline{z^{\theta^m}/z}=1$. Hence $\cN q_1=\Psi^m(q_1)=q_1$, again contradicting~\eqref{eq:noK}.
\end{proof}

\begin{remark}
For $m=3,5,7$ we also confirmed Proposition~\ref{prop:B} by exhaustive search. For every $T\in K^*$ and $e\in\F_2$ we enumerated all $S\in\GL(2,K)$ satisfying (a)--(c) ($280$, $5704$ and $96520$ solutions, respectively) and checked that none of them satisfies (d).
\end{remark}

\section*{Declaration of generative AI use}
The author used Claude (Anthropic) to improve the exposition, assist in checking mathematical arguments, and support the development of proofs based on ideas provided by the author. All mathematical results and proofs were reviewed and verified by the author, who takes full responsibility for the content of this manuscript.

\section*{Acknowledgements}
The research of M. Calderini was supported by the Italian Ministry of University and Research through the PRIN 2022 project (grant No. 2022RFAZCJ). The author is a member of the INdAM Research Group GNSAGA.

\end{document}